\documentclass[11pt]{amsart}
\usepackage{amsmath,amssymb,amsthm}
\usepackage[margin=1.15in]{geometry}
\usepackage{enumitem}
\usepackage[hidelinks]{hyperref}
\newtheorem{theorem}{Theorem}[section]
\newtheorem{mainthm}{Theorem}

\newtheorem{lemma}[theorem]{Lemma}
\newtheorem{proposition}[theorem]{Proposition}
\newtheorem{corollary}[theorem]{Corollary}
\newtheorem{conjecture}[theorem]{Conjecture}
\theoremstyle{definition}
\newtheorem{definition}[theorem]{Definition}
\newtheorem{remark}[theorem]{Remark}
\newtheorem{evidence}[theorem]{Numerical evidence}

\newcommand{\C}{\mathbb{C}}
\newcommand{\per}{\operatorname{per}}
\newcommand{\Gram}{\operatorname{Gram}}
\newcommand{\ip}[2]{\langle #1,#2\rangle}
\newcommand{\nm}[1]{\lVert #1\rVert}
\newcommand{\ov}[1]{\overline{#1}}
\newcommand{\re}{\operatorname{Re}}
\newcommand{\pd}{\partial}
\newcommand{\Done}{\mathrm{D1}}
\newcommand{\cut}{\mathrm{CUT}}
\newcommand{\bk}{\mathfrak b}
\newcommand{\ARCHIVE}{\url{https://doi.org/10.5281/zenodo.25304198}}

\begin{document}

\title[A sharp cut inequality for block permanents]{A sharp cut inequality and four-block bounds for Marcus's block-permanent conjecture with $2\times2$ blocks}

\author{Adithya Prabha}
\author{Yash Pattekar}
\address{University of California, Berkeley, CA, USA}
\email{adithya\_prabha@berkeley.edu}
\email{yashp@berkeley.edu}
\date{December 2026}

\begin{abstract}
Let $A$ be a positive semidefinite $2m\times2m$ matrix in $2\times2$ blocks $A_{ij}$ and $G=[\per A_{ij}]$. Marcus's conjecture asserts $\per A\ge\per G$, with equality only for block diagonal $A$ when the diagonal blocks are positive definite.
Using the Fischer inner product, we prove a directional inequality for a linear form times two arbitrary quadratic forms. From it we derive a sharp cut inequality, with constant $\frac12$, for cutting off one block; this gives a certificate-free proof of the case $m=3$ with an explicit gap bound.
An exact identity reduces $m$ blocks to a directional inequality $\Done(m)$. We prove $\Done(4)$, and hence the conjecture at four blocks with a per-block gap bound (computer-assisted, with exact rational certificates).
The inequality for $m\le4$ was announced by Tubbenhauer, and the case $m=3$ with its equality clause by Yi, Gill and Bu; our proofs are independent, and at $m=4$ give a stronger quantitative bound.
The directional inequality $\Done(5)$, which would give the case $m=5$, remains open.
\end{abstract}

\maketitle

\section{Introduction}\label{sec:intro}

Let $A\in\C^{mk\times mk}$ be Hermitian positive semidefinite (PSD), partitioned into $k\times k$ blocks $A_{ij}$, and let $G=[\per A_{ij}]_{i,j=1}^m$.
Marcus's conjecture (\cite[Conjecture~9]{MM}; see also \cite[Conj.~3]{Wa} and the survey \cite{Zh}) asserts:
\begin{enumerate}[label=(\Roman*)]
\item $\per A\ge \per G$;
\item if every $A_{ii}$ is positive definite, then equality holds if and only if $A=A_{11}\oplus\cdots\oplus A_{mm}$.
\end{enumerate}
The case $m=2$ is due to Lieb \cite{Li}. Tubbenhauer \cite{Tu} has announced a proof of (I) for $m\le4$ and every $k$, and in further cases; the smallest case not covered there is $(m,k)=(5,2)$. Since then Petkov \cite{Pe} has announced (I) and (II) for six $2\times2$ blocks, referring to a companion treatment of five (see \S\ref{sec:related}).

This paper is about $2\times2$ blocks. In the Fischer inner product (\S\ref{sec:prelim}) each block becomes a product $p_i$ of two linear forms, with $\per A=\nm{p_1\cdots p_m}^2$ and $G_{ij}=\ip{p_i}{p_j}$. Splitting off the factor $p_i$ decomposes
\[\per A=T_0^{(i)}+T_1^{(i)}+T_2^{(i)}\]
into three nonnegative \emph{cut terms} (Definition~\ref{def:T}); the first is $\per A_{ii}$ times the permanent of $A$ with block $i$ deleted. We drop the superscript when the block is clear.

\begin{mainthm}[Three blocks]\label{thm:A}
Let $A$ be a PSD $6\times6$ matrix in $2\times2$ blocks. For each block $i$,
\[T_0+\tfrac12T_1\ \ge\ \per G,\qquad\text{and therefore}\qquad \per A-\per G\ \ge\ \tfrac12T_1+T_2 .\]
The constant $\frac12$ in the first inequality cannot be lowered. If $\per A_{ii}>0$ for $i=1,2,3$, then $\per A=\per G$ only when $A$ is block diagonal.
\end{mainthm}

The condition $\per A_{ii}>0$ says that the diagonal entries of $A$ are positive, which is weaker than positive definiteness of the diagonal blocks. Statements (I) and (II) for three $2\times2$ blocks were announced by Yi, Gill and Bu \cite{YGB}, whose proof relies on a certificate found by computer, and (I) is also covered by \cite{Tu}. The cut inequality and the resulting lower bound for $\per A-\per G$ are new, apart from a special case implicit in \cite{Yu} (\S\ref{sec:related}), and the proof given here is by hand. It rests on an inequality for a unit vector $e$, the linear form $\ell_e$ attached to it, and two arbitrary quadratic forms $a,b$ (Lemma~\ref{lem:D1}):
\[\nm{\ell_e\,ab}^2\ \ge\ \nm a^2\nm b^2+|\ip ab|^2+\nm{\ip a{\ell_e^2}\,b+\ip b{\ell_e^2}\,a}^2 .\]

The same argument handles any number of blocks once the analogue of this inequality is available. We say that $\Done(m)$ holds if
\[\nm{\ell_e\,p_2\cdots p_m}^2+\per\Gram(p_2,\dots,p_m)\ \ge\ \per\Gram(\ell_e^2,p_2,\dots,p_m)\]
for every unit vector $e$ and all products $p_2,\dots,p_m$ of two linear forms (Conjecture~\ref{conj:D1}).

\begin{mainthm}[Reduction]\label{thm:B}
Let $m\ge2$ and suppose that $\Done(m)$ holds. Then for every PSD $2m\times2m$ matrix $A$ in $2\times2$ blocks and every block $i$,
\[T_0+\tfrac12T_1\ \ge\ \per G\qquad\text{and}\qquad \per A-\per G\ \ge\ \tfrac12T_1+T_2 ,\]
and if $\per A_{ii}>0$ for all $i$, then $\per A=\per G$ only when $A$ is block diagonal.
\end{mainthm}

Thus $(5,2)$, the first case of (I) not covered by \cite{Tu}, would follow from $\Done(5)$, an inequality between permanents of Gram matrices built from nine vectors. We have not been able to prove $\Done(5)$; Evidence~\ref{ev:D1} supports it numerically, and \S\ref{ss:five} explains where the four-block method breaks down.

\begin{mainthm}[Four blocks; computer-assisted]\label{thm:C}
$\Done(4)$ holds. Consequently, for every PSD $8\times8$ matrix $A$ in $2\times2$ blocks,
\[\per A-\per G\ \ge\ \tfrac12T_1^{(i)}+T_2^{(i)}\qquad(i=1,\dots,4),\]
and if $\per A_{ii}>0$ for all $i$, then $\per A=\per G$ only when $A$ is block diagonal.
\end{mainthm}

To prove Theorem~\ref{thm:C} we reduce $\Done(4)$ to the nonnegativity of a family of quartic forms in two real parameters, and certify this on five sectors by sum-of-squares identities with exact rational coefficients. The certificates are publicly available, together with a checker and an independently written second implementation of every exact step (\S\ref{sec:status}). Inequality (I) for four blocks is part of the announcement \cite{Tu}, where it is obtained by a diagrammatic method unrelated to ours. No explicit lower bound is stated there; the bound in Theorem~\ref{thm:C} is stronger than the one we could extract from that proof, whereas the equality clause can also be derived from it (Remark~\ref{rem:tuavg}).

\smallskip\noindent\textbf{Organisation.} Section~\ref{sec:prelim} collects the tools. Theorem~\ref{thm:A} is proved in \S\S\ref{sec:D1}--\ref{sec:cut} (Theorem~\ref{thm:cut}, Proposition~\ref{prop:sharp}, Corollary~\ref{cor:32}), Theorem~\ref{thm:B} in \S\ref{sec:red} (Theorem~\ref{thm:red}), and Theorem~\ref{thm:C} in \S\ref{sec:four} (Corollaries~\ref{cor:D14} and~\ref{cor:42}). Section~\ref{sec:rem} relates the conjecture to Chollet's and records several strengthenings that fail, and \S\ref{sec:related} discusses related work. The numerical values in our examples and counterexamples are exact, and the script \texttt{verify.py} in the accompanying archive (\S\ref{sec:status}) reproduces them.

\section{Preliminaries}\label{sec:prelim}

\subsection{Fischer product}
Write $z=(z_1,\dots,z_d)$, $\ell_v(z)=\sum_iv_iz_i$ for $v\in\C^d$, and $\ip vw=\sum_iv_i\ov{w_i}$. For elements $u_1,\dots,u_n$ of an inner product space (vectors or polynomials), we write $\Gram(u_1,\dots,u_n)$ for the $n\times n$ Gram matrix, whose $(i,j)$ entry is $\ip{u_i}{u_j}$.
For polynomials $f=\sum_\alpha f_\alpha z^\alpha$ and $g=\sum_\alpha g_\alpha z^\alpha$ the \emph{Fischer product} is
\[\ip fg=\sum_\alpha \alpha!\,f_\alpha\ov{g_\alpha},\qquad \nm f^2=\ip ff.\]
Monomials are orthogonal, and $\ip{\ell_v}{\ell_w}=\ip vw$. For a polynomial $g$ put $g^*(\pd)=\sum_\gamma\ov{g_\gamma}\,\pd^\gamma$.

\begin{lemma}\label{lem:adj}
\begin{enumerate}[label=(\alph*)]
\item $\ip{gf}{h}=\ip{f}{g^*(\pd)h}$ for all polynomials $f,g,h$.
\item If $g$ and $h$ are homogeneous of the same degree, then $g^*(\pd)h$ is the constant $\ip hg$.
\item If $U$ is unitary, then $\ip{f\circ U}{g\circ U}=\ip fg$.
\end{enumerate}
\end{lemma}
\begin{proof}
(a) Since $(g_1g_2)^*(\pd)=g_1^*(\pd)\,g_2^*(\pd)$ and both sides are sesquilinear, it suffices to take $g=z_j$ (then iterate) and monomials $f=z^\alpha$, $h=z^\beta$. Then $\ip{z^{\alpha+e_j}}{z^\beta}=\beta!\,\delta_{\alpha+e_j,\beta}$ and $\ip{z^\alpha}{\pd_jz^\beta}=\beta_j(\beta-e_j)!\,\delta_{\alpha,\beta-e_j}=\beta!\,\delta_{\alpha+e_j,\beta}$.
(b) $\pd^\gamma z^\beta=\gamma!\,\delta_{\gamma\beta}$ when $|\gamma|=|\beta|$, so $g^*(\pd)h=\sum_\gamma\ov{g_\gamma}h_\gamma\gamma!$.
(c) $\ip fg=\mathbb E[f(Z)\ov{g(Z)}]$ for $Z$ a standard complex Gaussian vector in $\C^d$, because $\mathbb E[Z^\alpha\ov{Z^\beta}]=\alpha!\,\delta_{\alpha\beta}$. The law of $Z$ is $U$-invariant.
\end{proof}

\begin{lemma}[Permanent formula]\label{lem:perm}
$\ip{\ell_{u_1}\cdots\ell_{u_n}}{\ell_{w_1}\cdots\ell_{w_n}}=\per[\ip{u_i}{w_j}]_{i,j=1}^n$.
\end{lemma}
\begin{proof}
By Lemma~\ref{lem:adj}(a), the left side is
\[\ip{\ell_{w_n}^*(\pd)(\ell_{u_1}\cdots\ell_{u_n})}{\ell_{w_1}\cdots\ell_{w_{n-1}}}.\]
The operator $\ell_{w}^*(\pd)=\sum_{s=1}^d\ov{w_s}\pd_s$ (sum over coordinates) is a derivation with $\ell_w^*(\pd)\ell_u=\ip uw$. Hence the left side equals
\[\sum_{i=1}^n\ip{u_i}{w_n}\,\ip{\textstyle\prod_{j\ne i}\ell_{u_j}}{\ell_{w_1}\cdots\ell_{w_{n-1}}}.\]
This is the expansion of the permanent along column $n$; induct on $n$.
\end{proof}

\begin{lemma}[Normal ordering]\label{lem:normal}
For polynomials $g,F$:
\[\nm{gF}^2=\sum_\alpha\frac1{\alpha!}\nm{(\pd^\alpha g)^*(\pd)F}^2.\]
In particular:
\begin{itemize}
\item $\nm{\ell F}^2=\nm\ell^2\nm F^2+\nm{\ell^*(\pd)F}^2$ for a linear form $\ell$;
\item $\ip{\ell q}{\ell'q'}=\ip\ell{\ell'}\ip q{q'}+\ip{\ell'^*(\pd)q}{\ell^*(\pd)q'}$ for linear forms $\ell,\ell'$ and polynomials $q,q'$.
\end{itemize}
\end{lemma}
\begin{proof}
For a polynomial $h$ we use Leibniz's rule in the form $h(\pd)(gF)=\sum_\alpha\frac1{\alpha!}(\pd^\alpha g)\,(\pd_\xi^\alpha h)(\pd)F$. By linearity it suffices to take $h=\xi^\beta$. Then $\frac1{\alpha!}\pd_\xi^\alpha\xi^\beta=\binom\beta\alpha\xi^{\beta-\alpha}$ for $\alpha\le\beta$ (and $0$ otherwise), and the formula is the classical $\pd^\beta(gF)=\sum_{\alpha\le\beta}\binom\beta\alpha\pd^\alpha g\,\pd^{\beta-\alpha}F$.
Take $h=g^*$ and note $\pd_\xi^\alpha g^*=(\pd^\alpha g)^*$. Then by Lemma~\ref{lem:adj}(a):
\[\nm{gF}^2=\ip{F}{g^*(\pd)(gF)}=\sum_\alpha\frac1{\alpha!}\ip{F}{(\pd^\alpha g)\,(\pd^\alpha g)^*(\pd)F}=\sum_\alpha\frac1{\alpha!}\nm{(\pd^\alpha g)^*(\pd)F}^2.\]
For the second special case: $\ell'^*(\pd)$ is a derivation and $\ell'^*(\pd)\ell=\ip\ell{\ell'}$. So $\ip{\ell q}{\ell'q'}=\ip{\ip\ell{\ell'}q+\ell\,\ell'^*(\pd)q}{q'}$, and Lemma~\ref{lem:adj}(a) gives the claim.
\end{proof}

\begin{definition}[Cut terms]\label{def:T}
For a quadratic form $q$ and a polynomial $F$ put
\[T_0=\nm q^2\nm F^2,\qquad T_1=\sum_{j=1}^d\nm{(\pd_jq)^*(\pd)F}^2,\qquad T_2=\nm{q^*(\pd)F}^2 .\]
By Lemma~\ref{lem:normal}, $\nm{qF}^2=T_0+T_1+T_2$. To see this, group the terms by $|\alpha|=2,1,0$; for $|\alpha|=2$, $\pd^\alpha q=\alpha!\,q_\alpha$ is constant and $\sum_{|\alpha|=2}\alpha!|q_\alpha|^2=\nm q^2$. Each $T_r$ is $\ge0$. For unitary $U$, $(q\circ U)^*(\pd)(F\circ U)=(q^*(\pd)F)\circ U$: indeed, for every polynomial $h$, Lemma~\ref{lem:adj}(a),(c) give $\ip h{(q\circ U)^*(\pd)(F\circ U)}=\ip{(q\circ U)h}{F\circ U}=\ip{q\,(h\circ U^{-1})}{F}=\ip{h\circ U^{-1}}{q^*(\pd)F}=\ip h{(q^*(\pd)F)\circ U}$. Hence $T_0$, $T_2$ and $\nm{qF}^2$ are invariant under $z\mapsto Uz$, and so is $T_1$.
\end{definition}

\subsection{The model}
Let $A\succeq0$ have order $2m$. Write $A=VV^*$ and let $v_{i1},v_{i2}\in\C^{2m}$ be the rows of $V$ belonging to block $i$, so that $A_{(ia),(jb)}=\ip{v_{ia}}{v_{jb}}$. Put $p_i=\ell_{v_{i1}}\ell_{v_{i2}}$. Lemma~\ref{lem:perm} gives
\begin{equation}\label{eq:model}
\per A=\nm{p_1\cdots p_m}^2,\qquad \per A_{ij}=\ip{p_i}{p_j}=G_{ij}.
\end{equation}
The \emph{atoms} of block $i$ are $\ell_{v_{i1}},\ell_{v_{i2}}$. Moreover $\per A_{ii}=\nm{\ell_{v_{i1}}}^2\nm{\ell_{v_{i2}}}^2+|\ip{v_{i1}}{v_{i2}}|^2$ (Lemma~\ref{lem:normal}), so $\per A_{ii}>0$ if and only if both atoms are nonzero. Cutting block $1$ means applying Definition~\ref{def:T} with $q=p_1$ and $F=p_2\cdots p_m$; then $\per A=T_0+T_1+T_2$.

A \emph{quadratic form} (\emph{quadric}) is $q(z)=z^{\mathsf T}Qz$ with $Q$ complex symmetric; its rank is $\operatorname{rank}Q$. By the Autonne--Takagi factorisation $Q=U^{\mathsf T}\operatorname{diag}(\sigma_1,\sigma_2,\dots)U$, with $U$ unitary and $\sigma_1\ge\sigma_2\ge\dots\ge0$. Hence $q\circ U^{-1}=\sum\sigma_iz_i^2$.
The quadrics of rank $\le2$ are exactly the products of two linear forms, since $\sigma_1w_1^2+\sigma_2w_2^2=(\sqrt{\sigma_1}w_1+i\sqrt{\sigma_2}w_2)(\sqrt{\sigma_1}w_1-i\sqrt{\sigma_2}w_2)$. Note $\nm{z_1^2}^2=2$ and $\ip q{z_1^2}=2q_{(2,0,\dots)}$.

\subsection{Laplace expansion}
Let $p_1,\dots,p_m$ be quadrics, $G=\Gram(p_1,\dots,p_m)$, and $G'=\Gram(p_2,\dots,p_m)$. For $c=(c_2,\dots,c_m)\in\C^{m-1}$ define
\[R(c)=\sum_{l,l'=2}^mc_l\,\ov{c_{l'}}\,\per G'[\hat l,\hat l'],\]
where $G'[\hat l,\hat l']$ is $G'$ with row $l$ and column $l'$ deleted.

\begin{lemma}\label{lem:laplace}
$\per G=G_{11}\per G'+R(c)$ with $c_l=G_{l1}=\ip{p_l}{p_1}$. The form $R$ is a positive semidefinite Hermitian form, so $R(x+\lambda y)+R(x-\lambda y)=2R(x)+2\lambda^2R(y)$ for real $\lambda$. (Conventions: the permanent of a $0\times0$ matrix is $1$; for $m=2$, $G'$ is $1\times1$ and $R(c)=|c_2|^2$.)
\end{lemma}
\begin{proof}
In $\per G=\sum_\sigma\prod_iG_{i\sigma(i)}$, the permutations with $\sigma(1)=1$ contribute $G_{11}\per G'$. If $\sigma(1)=l'\ne1$ and $\sigma(l)=1$, the remaining factors form a term of $\per G'[\hat l,\hat l']$; this gives $\sum_{l,l'}G_{l1}G_{1l'}\per G'[\hat l,\hat l']$, which is $R(c)$ since $G_{1l'}=\ov{c_{l'}}$.
Since $G'$ is PSD, $G'=\Gram(y_2,\dots,y_m)$ for some linear forms $y_l$. By Lemma~\ref{lem:perm}, $\per G'[\hat l,\hat l']=\ip{Y_{\hat l}}{Y_{\hat l'}}$ with $Y_{\hat l}=\prod_{i\ne l}y_i$ (an empty product is $1$, so $Y_{\hat 2}=1$ when $m=2$), so $R(c)=\nm{\sum_lc_lY_{\hat l}}^2\ge0$.
\end{proof}

\subsection{The directional gap}
For a unit vector $e$ and quadrics $p_2,\dots,p_m$ ($m\ge2$) with $P=p_2\cdots p_m$ and $G'=\Gram(p_2,\dots,p_m)$ define
\[\Done_e(p_2,\dots,p_m)=\nm{\ell_eP}^2-\per G'-R(c^{(e)}),\qquad c^{(e)}_l=\ip{p_l}{\ell_e^2}.\]
By Lemma~\ref{lem:laplace} (applied to $(\ell_e^2,p_2,\dots,p_m)$, with $\nm{\ell_e^2}^2=2$) this equals
\begin{equation}\label{eq:D1alt}
\Done_e(p_2,\dots,p_m)=\nm{\ell_eP}^2+\per G'-\per\Gram(\ell_e^2,p_2,\dots,p_m).
\end{equation}
For $m=3$ and $(p_2,p_3)=(a,b)$, $R(c^{(e)})=\nm{c^{(e)}_2b+c^{(e)}_3a}^2$, so
\begin{equation}\label{eq:D1ab}
\Done_e(a,b)=\nm{\ell_e\,ab}^2-\nm a^2\nm b^2-|\ip ab|^2-\nm{u_e}^2,\qquad u_e=\ip a{\ell_e^2}\,b+\ip b{\ell_e^2}\,a .
\end{equation}

\section{A directional inequality for two quadratic forms}\label{sec:D1}

We use the directional gap $\Done_e(a,b)$ of \eqref{eq:D1ab}.

\begin{lemma}[Directional inequality]\label{lem:D1}
For every unit vector $e\in\C^d$ and \emph{all} quadrics $a,b$ on $\C^d$, $\Done_e(a,b)\ge0$. Equivalently, by \eqref{eq:D1alt},
\[\nm{\ell_e\,ab}^2+\per\Gram(a,b)\ \ge\ \per\Gram(\ell_e^2,a,b).\]
\end{lemma}

\begin{proof}
\emph{Normalisation.} All terms are Fischer products of polynomials built from $\ell_e,a,b$, so they are unchanged by a unitary substitution $z\mapsto Uz$ (Lemma~\ref{lem:adj}(c)). Choose $U$ with $\ell_e\circ U=z_1$. So assume $e=e_1$, and write $z=(z_1,z')$ and
\[a=\alpha z_1^2+z_1a_1+a_0,\qquad b=\beta z_1^2+z_1b_1+b_0 .\]
Here $a_1=\ell_\varepsilon(z')$ and $b_1=\ell_\gamma(z')$ are linear, and $a_0=z'^{\mathsf T}A_0z'$, $b_0=z'^{\mathsf T}B_0z'$ with $A_0,B_0$ symmetric. Put
\[\xi =\alpha\ov{\beta},\quad \eta =\ip{a_1}{b_1},\quad \omega =\ip{a_0}{b_0},\quad \phi =a_1^*(\pd)b_0,\quad \psi =b_1^*(\pd)a_0,\quad \chi=\ip{b_1^*(\pd)b_0}{a_1^*(\pd)a_0},\]
\[L=\alpha b_1+\beta a_1,\qquad M=\alpha b_0+\beta a_0,\qquad N=a_1b_1,\qquad K=a_1b_0+b_1a_0 .\]

\emph{Step 1: grading in $z_1$.} For $g,h\in\C[z']$, $\ip{z_1^jg}{z_1^kh}=\delta_{jk}\,j!\,\ip gh$. Now $ab=\sum_{k=0}^4z_1^k\pi_k$ with
\[\pi_4=\alpha\beta,\quad \pi_3=L,\quad \pi_2=M+N,\quad \pi_1=K,\quad \pi_0=a_0b_0,\]
so $\nm{z_1ab}^2=\sum_k(k+1)!\nm{\pi_k}^2$. Also $\ip a{z_1^2}=2\alpha$ and $\ip b{z_1^2}=2\beta$, so $u_{e_1}=2\alpha b+2\beta a=4\alpha\beta z_1^2+2z_1L+2M$. Hence
\begin{align}
\nm{z_1ab}^2&=120|\xi |^2+24\nm L^2+6\nm{M+N}^2+2\nm K^2+\nm{a_0b_0}^2,\notag\\
\nm{u_{e_1}}^2&=32|\xi |^2+4\nm L^2+4\nm M^2,\notag\\
\nm a^2\nm b^2&=(2|\alpha|^2+\nm{a_1}^2+\nm{a_0}^2)(2|\beta|^2+\nm{b_1}^2+\nm{b_0}^2),\notag\\
|\ip ab|^2&=|2\xi +\eta +\omega |^2.\label{eq:grad}
\end{align}

\emph{Step 2: identities in $z'$.} By Lemma~\ref{lem:normal} and Lemma~\ref{lem:adj}:
\begin{align*}
&\text{(i)}\ \ \nm N^2=\nm{a_1}^2\nm{b_1}^2+|\eta |^2;\\
&\text{(ii)}\ \ \ip MN=\alpha\ip{\phi }{b_1}+\beta\ip{\psi }{a_1}\ (\text{since }\ip{b_0}{a_1b_1}=\ip{a_1^*(\pd)b_0}{b_1},\ \ip{a_0}{a_1b_1}=\ip{b_1^*(\pd)a_0}{a_1});\\
&\text{(iii)}\ \ \nm K^2=\tau+\nm \phi ^2+\nm \psi ^2+2\re\chi,\qquad \tau:=\nm{a_1}^2\nm{b_0}^2+\nm{b_1}^2\nm{a_0}^2+2\re(\eta \ov{\omega});\\
&\text{(iv)}\ \ \nm{a_0b_0}^2=\nm{a_0}^2\nm{b_0}^2+|\omega |^2+16\nm{\ov{A_0}B_0}_F^2;\\
&\text{(v)}\ \ \chi=4\,\varepsilon^{\mathsf T}\ov{A_0}B_0\ov{\gamma}.
\end{align*}
For (iii), use $\nm{a_1b_0}^2=\nm{a_1}^2\nm{b_0}^2+\nm \phi ^2$, $\nm{b_1a_0}^2=\nm{b_1}^2\nm{a_0}^2+\nm \psi ^2$ and $\ip{a_1b_0}{b_1a_0}=\eta \ov{\omega}+\chi$ (Lemma~\ref{lem:normal}).
For (iv), apply Definition~\ref{def:T} with $q=a_0$ and $F=b_0$. Here $T_2=|\omega |^2$ by Lemma~\ref{lem:adj}(b). For $T_1$: $(\pd_ja_0)^*(\pd)=2\sum_k\ov{(A_0)_{jk}}\pd_k$ and $\pd_kb_0=2(B_0z')_k$, so $(\pd_ja_0)^*(\pd)b_0$ is the linear form with coefficient vector $4(\ov{A_0}B_0)_{j,\cdot}$; summing the squared norms over $j$ gives $16\nm{\ov{A_0}B_0}_F^2$.
For (v), $b_1^*(\pd)b_0$ and $a_1^*(\pd)a_0$ have coefficient vectors $2B_0\ov{\gamma}$ and $2A_0\ov{\varepsilon}$, so $\chi=4(A_0\ov{\varepsilon})^*B_0\ov{\gamma}=4\varepsilon^{\mathsf T}\ov{A_0}B_0\ov{\gamma}$.

\emph{Step 3: collecting terms.} Expand \eqref{eq:grad} using
\begin{itemize}
\item $\nm M^2=|\alpha|^2\nm{b_0}^2+|\beta|^2\nm{a_0}^2+2\re(\xi \ov{\omega})$;
\item $\nm{M+N}^2=\nm M^2+\nm N^2+2\re\ip MN$;
\item (i)--(iv).
\end{itemize}
In $\Done_{e_1}=\nm{z_1ab}^2-\nm a^2\nm b^2-|\ip ab|^2-\nm{u_{e_1}}^2$ the coefficients combine as follows:
\begin{itemize}
\item $|\xi |^2$: $120-32-4-4=80$;
\item $\nm L^2$: $24-4=20$, of which $2\nm L^2$ cancels the terms $2|\alpha|^2\nm{b_1}^2+2|\beta|^2\nm{a_1}^2$ of $\nm a^2\nm b^2$ together with $4\re(\xi \ov{\eta})$ of $|\ip ab|^2$; this leaves $18\nm L^2$;
\item $\nm M^2$ (coefficient $6-4=2$) cancels exactly against $2|\alpha|^2\nm{b_0}^2+2|\beta|^2\nm{a_0}^2$ and $4\re(\xi \ov{\omega})$;
\item $\nm{a_1}^2\nm{b_1}^2$ and $|\eta |^2$: $6-1=5$ each;
\item $\tau$: $2-1=1$ (the $2\re(\eta \ov{\omega})$ of $|\ip ab|^2$ is absorbed here);
\item $\nm{a_0}^2\nm{b_0}^2$ and $|\omega |^2$: $1-1=0$.
\end{itemize}
The result is
\begin{equation}\label{eq:expansion}
\begin{split}
\Done_{e_1}={}&80|\xi |^2+18\nm L^2+12\re\!\big(\alpha\ip \phi {b_1}+\beta\ip \psi {a_1}\big)+5\nm{a_1}^2\nm{b_1}^2+5|\eta |^2\\
&+\tau+2\nm \phi ^2+2\nm \psi ^2+4\re\chi+16\nm{\ov{A_0}B_0}_F^2 .
\end{split}
\end{equation}

\emph{Step 4: sum of squares.} We claim
\begin{equation}\label{eq:SOS}
\begin{aligned}
\Done_{e_1}={}&2\nm{\phi +3\ov{\alpha}b_1}^2+2\nm{\psi +3\ov{\beta}a_1}^2+5\big|\eta +\tfrac{18}5\xi \big|^2+\tfrac{76}5|\xi |^2\\
&+\nm{a_1}^2\nm{b_1}^2+\nm{a_1\otimes b_0+b_1\otimes a_0}^2+4\nm{\ov{\varepsilon}\gamma^{\mathsf T}+2\ov{A_0}B_0}_F^2 ,
\end{aligned}
\end{equation}
where the tensor norm is that of the Hilbert tensor product of the Fischer spaces, so $\nm{a_1\otimes b_0+b_1\otimes a_0}^2=\tau$. Expanding the right side:
\begin{itemize}
\item $2\nm{\phi +3\ov{\alpha}b_1}^2=2\nm \phi ^2+12\re(\alpha\ip \phi {b_1})+18|\alpha|^2\nm{b_1}^2$, and symmetrically for $\psi $;
\item $5|\eta +\frac{18}5\xi |^2+\frac{76}5|\xi |^2=5|\eta |^2+36\re(\xi \ov{\eta})+80|\xi |^2$;
\item $4\nm{\ov{\varepsilon}\gamma^{\mathsf T}+2\ov{A_0}B_0}_F^2=4\nm{a_1}^2\nm{b_1}^2+16\re\operatorname{tr}(\ov{\gamma}\varepsilon^{\mathsf T}\ov{A_0}B_0)+16\nm{\ov{A_0}B_0}_F^2=4\nm{a_1}^2\nm{b_1}^2+4\re\chi+16\nm{\ov{A_0}B_0}_F^2$, by (v).
\end{itemize}
Since $18\nm L^2=18|\alpha|^2\nm{b_1}^2+18|\beta|^2\nm{a_1}^2+36\re(\xi \ov{\eta})$, the sum is \eqref{eq:expansion}. Every term of \eqref{eq:SOS} is $\ge0$.
\end{proof}

\begin{remark}[Equality]\label{rem:D1eq}
Let $a,b\ne0$, and use the notation of the proof, i.e.\ the coefficients $\alpha,\beta,a_1,b_1,A_0,B_0$ taken after the normalisation $e=e_1$. Every term of \eqref{eq:SOS} vanishes if and only if $a_1=b_1=0$, $\alpha\beta=0$ and $\ov{A_0}B_0=0$.
To see that $a_1=0$, note first that $\nm{a_1}\nm{b_1}=0$. If $a_1=0\ne b_1$, then $\tau=0$ forces $a_0=0$, so $\alpha\ne0$, and $\phi =0$ forces $3\ov{\alpha}b_1=0$, a contradiction. The case $b_1=0\ne a_1$ is symmetric.
Examples of equality: $(a,b)=(z_2^2,z_3^2)$ and $(z_1^2,z_2^2)$. In the second, $\nm{z_1\cdot z_1^2z_2^2}^2=12=4+8$ although $\pd_{z_1}(ab)\neq0$.
\end{remark}

\begin{remark}
For products of linear forms, Lemma~\ref{lem:D1} is an inequality between permanents of Gram matrices of five vectors $e,x_1,x_2,y_1,y_2$ (Proposition~\ref{prop:D1props}(c)). Theorem~\ref{thm:cut} needs the lemma for quadrics of any rank, not only for products.
\end{remark}

\section{The sharp cut inequality at three blocks}\label{sec:cut}

\begin{proposition}[Cut identity]\label{prop:identity}
Let $m\ge2$, $d\ge2$, $t\in[0,1]$, $p_1=z_1^2+tz_2^2$, and let $p_2,\dots,p_m$ be arbitrary quadrics on $\C^d$. With $T_r$ the cut terms of $p_1$ against $P=p_2\cdots p_m$ and $c^{(i)}=c^{(e_i)}$:
\[T_0+\tfrac12T_1-\per G=2\,\Done_{e_1}(p_2,\dots,p_m)+2t^2\,\Done_{e_2}(p_2,\dots,p_m)+R\big(c^{(1)}-t\,c^{(2)}\big).\]
\end{proposition}
\begin{proof}
We have $\nm{p_1}^2=2+2t^2$, so $T_0=(2+2t^2)\nm P^2$. Also $\pd_1p_1=2z_1$ and $\pd_2p_1=2tz_2$ (with $t$ real), and $\pd_jp_1=0$ for $j\ge3$, so $T_1=4\nm{\pd_1P}^2+4t^2\nm{\pd_2P}^2$. Next, $c_l=\ip{p_l}{p_1}=c^{(1)}_l+t\,c^{(2)}_l$, so by Lemma~\ref{lem:laplace}, $\per G=(2+2t^2)\per G'+R(c^{(1)}+tc^{(2)})$. By Lemma~\ref{lem:normal}, $\nm{z_iP}^2=\nm P^2+\nm{\pd_iP}^2$. Therefore
\[T_0+\tfrac12T_1-\per G=2\big(\nm{z_1P}^2-\per G'\big)+2t^2\big(\nm{z_2P}^2-\per G'\big)-R(c^{(1)}+tc^{(2)}).\]
The right side equals $2\Done_{e_1}+2R(c^{(1)})+2t^2\Done_{e_2}+2t^2R(c^{(2)})-R(c^{(1)}+tc^{(2)})$. Conclude with the parallelogram law of Lemma~\ref{lem:laplace} (with $\lambda=t$).
\end{proof}

\begin{theorem}[$\cut_{1/2}(3,2)$]\label{thm:cut}
Let $p_1$ be a quadric of rank at most two, and let $p_2,p_3$ be arbitrary quadrics. Let $T_0,T_1,T_2$ be the cut terms of $p_1$ against $p_2p_3$, and $G=\Gram(p_1,p_2,p_3)$. Then
\[T_0+\tfrac12T_1\ \ge\ \per G .\]
\end{theorem}
\begin{proof}
We may assume $d\ge2$: adjoining a variable changes no Fischer product, no $T_r$ and no entry of $G$. If $p_1=0$ both sides vanish. If $p_1\ne0$, then by Takagi (\S\ref{sec:prelim}) there is a unitary $U$ with $p_1\circ U^{-1}=s(z_1^2+tz_2^2)$, where $s>0$ and $t\in[0,1]$. Substitute $z\mapsto U^{-1}z$ in all three forms; this changes neither $T_r$ nor $G$ (Lemma~\ref{lem:adj}(c), Definition~\ref{def:T}). Both sides are homogeneous of degree $2$ in $p_1$: each term of $\per G$ contains either $G_{11}$ or $G_{1l'}G_{l1}$. So we may take $s=1$. Proposition~\ref{prop:identity} with $m=3$ and Lemma~\ref{lem:D1} for $e=e_1,e_2$ give
\[T_0+\tfrac12T_1-\per G=2\Done_{e_1}(p_2,p_3)+2t^2\Done_{e_2}(p_2,p_3)+\nm{u_{e_1}-t\,u_{e_2}}^2\ \ge0. \qedhere\]
\end{proof}

\begin{remark}[Equality in Theorem~\ref{thm:cut}]\label{rem:cuteq}
If $p_2=0$ or $p_3=0$, both sides of the inequality vanish. Let $p_2,p_3\ne0$, and bring $p_1\ne0$ to the normal form $z_1^2+tz_2^2$, $t\in[0,1]$, as in the proof. By the identity displayed there, equality $T_0+\frac12T_1=\per G$ holds if and only if
\[\Done_{e_1}(p_2,p_3)=0,\qquad t\,\Done_{e_2}(p_2,p_3)=0,\qquad u_{e_1}=t\,u_{e_2}.\]
By Remark~\ref{rem:D1eq}, writing $p_2=\alpha z_1^2+z_1a_1+a_0$ and $p_3=\beta z_1^2+z_1b_1+b_0$ as in the proof of Lemma~\ref{lem:D1}, the first condition holds if and only if $a_1=b_1=0$, $\alpha\beta=0$ and $\ov{A_0}B_0=0$; the second (for $t>0$) is the same condition with the roles of $z_1$ and $z_2$ exchanged. Equality is attained, for instance, in Proposition~\ref{prop:sharp}(a) below. We do not simplify these conditions further.
\end{remark}

\begin{proposition}[Sharpness]\label{prop:sharp}
\begin{enumerate}[label=(\alph*)]
\item The constant $\frac12$ is best possible. Let $p_1=p_2=z_1z_2$ and $p_3=z_3^2$; in matrix terms, blocks $1$ and $2$ both have atoms $(e_1,e_2)$ and block $3$ has atoms $(e_3,e_3)$. Then $T_0=2$, $T_1=4$, $T_2=2$ and $\per G=4$, so $T_0+\theta T_1\ge\per G$ forces $\theta\ge\frac12$. Adding further blocks in fresh variables multiplies all four quantities by the same factor, so $\frac12$ is also optimal for every $m\ge3$.
\item Without the rank condition the inequality fails. Let $p_1=p_2=q=z_1^2+z_2^2+z_3^2$ and $p_3=z_4^2$. Then $T_0=72$, $T_1=96$ and $\per G=144$, so $T_0+\frac12T_1-\per G=-24$. More generally, for $p_1=p_2=\sum_{i\le d}z_i^2$ (with $m=2$) one has $T_0=T_2=4d^2$, $T_1=16d$ and $\per G=8d^2$, so $T_0+\theta T_1\ge\per G$ holds if and only if $\theta\ge d/4$.
\end{enumerate}
\end{proposition}
\begin{proof}
Direct computation. For (a): $G_{11}=G_{12}=G_{22}=1$, $G_{33}=2$ and $G_{13}=G_{23}=0$, so $\per G=4$. Next, $T_0=\nm{z_1z_2z_3^2}^2=2$, and $T_1=\nm{\pd_2(z_1z_2z_3^2)}^2+\nm{\pd_1(z_1z_2z_3^2)}^2=2+2$. For (b): $\nm q^2=2d$ and $T_1=\sum_j\nm{2\pd_jq}^2=16d$.
\end{proof}

\begin{remark}[$m=2$]\label{rem:m2}
For $m=2$, by definition and Lemma~\ref{lem:normal}, $\Done_{e_1}(b)=\nm{z_1b}^2-\nm b^2-|\ip b{z_1^2}|^2=\nm{\pd_1b}^2-|\ip b{z_1^2}|^2=\nm{b_1}^2\ge0$ (notation of \S\ref{sec:D1}: with $b=\beta z_1^2+z_1b_1+b_0$ one has $\nm{\pd_1b}^2=4|\beta|^2+\nm{b_1}^2$ and $\ip b{z_1^2}=2\beta$). Hence, by Proposition~\ref{prop:identity} with $m=2$, $T_0+\frac12T_1\ge\per G$ for $p_1$ of rank $\le2$ and $p_2$ arbitrary. Since $\nm{p_1p_2}^2=T_0+T_1+T_2$, this gives $\nm{p_1p_2}^2\ge\per\Gram(p_1,p_2)$, and in particular (I) at $(2,2)$. For two products of linear forms, where $\per G=T_0+|G_{12}|^2$, it is the bound $T_1\ge2|\per A_{12}|^2$.
\end{remark}

\begin{corollary}[The case $(3,2)$]\label{cor:32}
Let $A\succeq0$ be $6\times6$ in $2\times2$ blocks, and let $T_r=T_r^{(i)}$ be the cut terms of block $i$ (any $i$). Then:
\begin{enumerate}[label=(\alph*)]
\item $\per A-\per G\ge\frac12T_1+T_2\ge0$;
\item if $\per A_{ii}>0$ for $i=1,2,3$, then $\per A=\per G$ if and only if $A$ is block diagonal.
\end{enumerate}
More generally, $\nm{q_1q_2q_3}^2\ge\per\Gram(q_1,q_2,q_3)$ whenever $q_1$ has rank $\le2$ and $q_2,q_3$ are arbitrary quadrics.
\end{corollary}
\begin{proof}
(a) Listing block $i$ first permutes the rows and columns of $G$ simultaneously, which leaves $\per G$ unchanged; so we may cut block $i$. By \eqref{eq:model}, $\per A=\nm{p_iP}^2=T_0+T_1+T_2$ with $P=\prod_{j\ne i}p_j$, and $p_i$ has rank $\le2$. Apply Theorem~\ref{thm:cut}. The general statement follows in the same way, because $\nm{q_1q_2q_3}^2=T_0+T_1+T_2$.

(b) If $A=A_{11}\oplus A_{22}\oplus A_{33}$, then $G$ is diagonal and $\per A=\prod_i\per A_{ii}=\per G$. Conversely, let $\per A=\per G$. By (a), $T_1^{(1)}=0$. Choose $U$ as in the proof of Theorem~\ref{thm:cut}; then $T_1^{(1)}=s^2\big(4\nm{\pd_1\tilde P}^2+4t^2\nm{\pd_2\tilde P}^2\big)$ with $P=p_2p_3$ and $\tilde P=P\circ U^{-1}$. Since $\per A_{22},\per A_{33}>0$, the polynomial $\tilde P$ is a product of four nonzero linear forms. Consider them in $\C[z_2,\dots][z_1]$: the $z_1$-degree of a product is the sum of the $z_1$-degrees of the factors, so $\pd_1\tilde P=0$ forces every factor to be free of $z_1$; if $t>0$, also free of $z_2$.
The (transformed) atoms $\lambda_1,\lambda_2$ of block $1$ satisfy $\lambda_1\lambda_2=s(z_1^2+tz_2^2)$. By unique factorisation they lie in $\C z_1$ if $t=0$, and in $\operatorname{span}(z_1,z_2)$ if $t>0$, because $z_1^2+tz_2^2=(z_1+i\sqrt t z_2)(z_1-i\sqrt tz_2)$. Hence every atom of block $1$ is orthogonal to every atom of blocks $2$ and $3$, that is, $A_{12}=A_{13}=0$. The same argument applied to block $2$ (listed first, as in (a)) gives $A_{23}=0$.
\end{proof}

\begin{remark}
Positivity of $\per A_{ii}$ is needed; $A_{ii}\ne0$ is not enough. If block $1$ has atoms $(e_1,0)$, then $\per A=\per G=0$ for any choice of the other blocks, and $A$ need not be block diagonal.
\end{remark}

\section{The reduction for general $m$}\label{sec:red}

Throughout this section $e$ is a unit vector, and a \emph{product} is a product of two linear forms. We write $\cut_{1/2}(m,2)$ for the statement that $T_0+\frac12T_1\ge\per G$ whenever $p_1$ is a quadric of rank $\le2$ and $p_2,\dots,p_m$ are products. The statements of this section are related by
\[\mathrm{H1}(m)\ \Longrightarrow\ \Done(m)\ \Longrightarrow\ \cut_{1/2}(m,2)\ \Longrightarrow\ \text{(I) and (II) at }(m,2).\]
Here $\Done(m)$ is Conjecture~\ref{conj:D1} and $\mathrm{H1}(m)$ is introduced in \S\ref{ss:H1}; the first implication is Proposition~\ref{prop:H1}, the second is Theorem~\ref{thm:red}(a), and the third is the proof of Theorem~\ref{thm:red}(b),(c), with (II) in its stronger form under $\per A_{ii}>0$.

\begin{conjecture}[$\Done(m)$]\label{conj:D1}
For every $d$, every unit vector $e\in\C^d$ and all products of two linear forms $p_2,\dots,p_m$ on $\C^d$,
\[\nm{\ell_e\,p_2\cdots p_m}^2+\per\Gram(p_2,\dots,p_m)\ \ge\ \per\Gram(\ell_e^2,p_2,\dots,p_m),\]
that is, $\Done_e(p_2,\dots,p_m)\ge0$. We write $\Done^{\rm gen}(m)$ for the same statement with $p_2,\dots,p_m$ arbitrary quadrics.
\end{conjecture}
$\Done^{\rm gen}(2)$ and $\Done^{\rm gen}(3)$ hold (Proposition~\ref{prop:D1props}(a)). $\Done(4)$ holds, in the stronger form in which only one of $p_2,p_3,p_4$ is required to have rank $\le2$ (Corollary~\ref{cor:D14}). We do not know whether $\Done^{\rm gen}(4)$ holds when all three quadrics have rank $\ge3$, and for $m\ge5$ the conjecture is unresolved; by Proposition~\ref{prop:H1} below, $\Done(5)$ would follow from $\mathrm{H1}(5)$ for test quadrics of rank $\le2$, the natural analogue of Theorem~\ref{thm:H12}.

\begin{theorem}[Reduction]\label{thm:red}
Let $m\ge2$ and assume $\Done(m)$. Then:
\begin{enumerate}[label=(\alph*)]
\item $T_0+\frac12T_1\ge\per G$ whenever $p_1$ has rank $\le2$ and $p_2,\dots,p_m$ are products of two linear forms. Under $\Done^{\rm gen}(m)$, this holds for arbitrary quadrics $p_2,\dots,p_m$.
\item Marcus (I) holds at $(m,2)$; more precisely, $\per A-\per G\ge\frac12T_1^{(i)}+T_2^{(i)}$ for every block $i$.
\item Marcus (II) holds at $(m,2)$ under the weaker hypothesis $\per A_{ii}>0$ (singular $A_{ii}$ allowed): if $\per A_{ii}>0$ for every $i$, then $\per A=\per G$ if and only if $A$ is block diagonal.
\end{enumerate}
In particular, (I) and (II) at $(5,2)$ follow from $\Done(5)$.
\end{theorem}
\begin{proof}
(a) is the proof of Theorem~\ref{thm:cut} (again with $d\ge2$ after adjoining a variable), with Proposition~\ref{prop:identity} for general $m$ and $\Done(m)$ in place of Lemma~\ref{lem:D1}; only the two directions $e=e_1,e_2$ are used. Note that $\Done(m)$ is invariant under unitary substitutions, and a unitary substitution maps products of linear forms to products of linear forms.
(b) and (c) follow from (a) exactly as in Corollary~\ref{cor:32}. For (c): the direction ``block diagonal $\Rightarrow$ equality'' is trivial; conversely, if $\per A=\per G$ then for each $i$, (b) gives $T_1^{(i)}=0$. Since $\per A_{ii}>0$, $p_i\ne0$, so $p_i$ has a Takagi normal form $s(z_1^2+tz_2^2)$ with $s>0$ after a unitary change of variables; since $\per A_{jj}>0$ for $j\ne i$, $\prod_{j\ne i}p_j$ is a product of nonzero linear forms. The factorisation argument of Corollary~\ref{cor:32}(b) then shows that the atoms of block $i$ are orthogonal to all other atoms. Doing this for every $i$ gives $A_{ij}=0$ for $i\ne j$.
\end{proof}

\begin{proposition}[Properties of $\Done(m)$]\label{prop:D1props}
\begin{enumerate}[label=(\alph*)]
\item $\Done^{\rm gen}(2)$ holds trivially ($\Done_{e_1}(b)=\nm{b_1}^2$), and $\Done^{\rm gen}(3)$ is Lemma~\ref{lem:D1}.
\item $\Done(m)$ implies (I) at $(m-1,2)$. Likewise $\Done^{\rm gen}(m)$ implies the inequality $\nm{q_2\cdots q_m}^2\ge\per\Gram(q_2,\dots,q_m)$ for all quadrics $q_2,\dots,q_m$. To see this, given $p_2,\dots,p_m$ on $\C^d$, adjoin a variable and take $e=e_{d+1}$, so that all $p_l$ are free of $e$: then $\nm{\ell_eP}^2=\nm P^2$ and $c^{(e)}=0$.
\item For $p_l=\ell_{x_l}\ell_{y_l}$, Conjecture~\ref{conj:D1} reads
\[\per\Gram(e,x_2,y_2,\dots,x_m,y_m)+\per G'\ \ge\ \per\begin{pmatrix}2&\ov{c}^{\mathsf T}\\ c&G'\end{pmatrix},\]
where
\[c_l=2\ip{x_l}e\ip{y_l}e,\qquad G'_{ll'}=\per\begin{pmatrix}\ip{x_l}{x_{l'}}&\ip{x_l}{y_{l'}}\\ \ip{y_l}{x_{l'}}&\ip{y_l}{y_{l'}}\end{pmatrix}.\]
For $m=5$ this is an inequality on nine vectors $e,x_2,\dots,y_5$; the left permanent has order $9$.
\item \emph{Equality families.} Let $m\ge3$, $e=e_1$, $s\ge0$, $p_2=z_1^2-s^2z_2^2$, and let $p_3,\dots,p_m$ be free of $z_1,z_2$ with $Q:=p_3\cdots p_m$. Then
\[\Done_{e_1}(p_2,\dots,p_m)=(6+2s^4)\big(\nm Q^2-\per\Gram(p_3,\dots,p_m)\big).\]
This vanishes whenever $p_3,\dots,p_m$ give equality in (I), for instance when their atoms are mutually orthogonal across blocks. For $s=0$, block $2$ has atoms $(e,e)$; for $s>0$, atoms $(e+su,e-su)$ with $u=e_2$. In both cases $\ip{e}{e\pm su}=1$, so $e$ is not orthogonal to the atoms of block $2$, and, if $Q\ne0$, then $\pd_eP=2z_1Q\ne0$, where $P=p_2\cdots p_m$. For $s=0$ the same conclusion holds if $p_3,\dots,p_m$ are only assumed free of $z_1$.
\end{enumerate}
\end{proposition}
\begin{proof}
(a), (b) and (c) follow from the definitions, Lemma~\ref{lem:laplace} and Lemma~\ref{lem:perm}; for (c), $c_l=\ip{\ell_{x_l}\ell_{y_l}}{\ell_e\ell_e}=2\ip{x_l}e\ip{y_l}e$.
(d) We use that the Fischer product is multiplicative for polynomials in disjoint sets of variables: if $f,f'$ involve only $z_1,z_2$ and $g,g'$ are free of $z_1,z_2$, then $\ip{fg}{f'g'}=\ip f{f'}\ip g{g'}$, because $\alpha!$ factors over the two sets of variables; in particular $\nm{fg}=\nm f\nm g$. Moreover, a homogeneous form of positive degree in $z_1,z_2$ alone (here $p_2$ and $z_1^2$) is orthogonal to every form of the same degree free of $z_1,z_2$, since they share no monomial. (For $s=0$ the same holds with $z_1$ alone in place of $z_1,z_2$.) Hence:
\begin{itemize}
\item $\nm{z_1P}^2=\nm{z_1^3-s^2z_1z_2^2}^2\nm Q^2=(6+2s^4)\nm Q^2$;
\item $G'=(2+2s^4)\oplus G''$ with $G''=\Gram(p_3,\dots,p_m)$, and $c=(2,0,\dots,0)$;
\item $R(c)=4\per G''$.
\end{itemize}
So $\Done=(6+2s^4)\nm Q^2-(2+2s^4)\per G''-4\per G''$.
\end{proof}

\subsection{A reduction of $\Done(4)$ to a statement with one free quadric}\label{ss:H1}
Fix a unit $e$ and quadrics $p_2,\dots,p_{m-1}$, put $F=\ell_e\,p_2\cdots p_{m-1}$, and let $q$ be a further quadric (the \emph{test quadric}). Write $T_r(q)$ for the cut terms of $q$ against $F$, and abbreviate
\[\Gram(p,q)=\Gram(p_2,\dots,p_{m-1},q),\qquad \Gram(\ell_e^2,p,q)=\Gram(\ell_e^2,p_2,\dots,p_{m-1},q).\]

\begin{definition}[$\mathrm{H1}(m)$]\label{def:H1}
$\mathrm{H1}(m)$ is the statement
\[T_0(q)+T_1(q)+\per\Gram(p,q)\ \ge\ \per\Gram(\ell_e^2,p,q)\]
for every unit $e$, all products of two linear forms $p_2,\dots,p_{m-1}$, and \emph{every} quadric $q$ (the test quadric $q$ need not be a product).
\end{definition}

\begin{remark}[The version with arbitrary $p_l$ is false]\label{rem:H1gen}
The restriction to products $p_2,\dots,p_{m-1}$ is essential: if they may be arbitrary quadrics, the inequality of $\mathrm{H1}(4)$ fails. Let $e=e_1$, $r\ge1$, $s_r=z_2^2+\dots+z_{r+1}^2$ (rank $r$), $p_2=q=s_r$ and $p_3=z_{r+2}^2$. Then $F=z_1s_rz_{r+2}^2$, and since the factors use disjoint variables, $\nm F^2=1\cdot2r\cdot2=4r$. Direct computation gives:
\begin{itemize}
\item $T_0(q)=\nm{s_r}^2\nm F^2=8r^2$ and $T_1(q)=\sum_{i=2}^{r+1}\nm{2\pd_{z_i}F}^2=4\sum_i\nm{2z_1z_iz_{r+2}^2}^2=32r$;
\item $T_2(q)=\nm{s_r^*(\pd)F}^2=\nm{\ip{s_r}{s_r}\,z_1z_{r+2}^2}^2=8r^2$;
\item $\per\Gram(s_r,z_{r+2}^2,s_r)=2\cdot\per\begin{pmatrix}2r&2r\\2r&2r\end{pmatrix}=16r^2$, and $\per\Gram(z_1^2,s_r,z_{r+2}^2,s_r)=2\cdot16r^2=32r^2$.
\end{itemize}
Hence
\[T_0+T_1+\per\Gram(p,q)-\per\Gram(\ell_e^2,p,q)=8r^2+32r+16r^2-32r^2=8r(4-r),\]
which is negative for $r\ge5$ (e.g.\ $-40$ at $r=5$, $d=7$). Here $\Done_e(s_r,z_{r+2}^2,s_r)=8r(4-r)+8r^2=32r>0$: the term $T_2$ dropped in Proposition~\ref{prop:H1} is what saves $\Done^{\rm gen}(4)$. So the reduction of Proposition~\ref{prop:H1} cannot be used with arbitrary $p_l$ and test quadrics of large rank. (With a test quadric of rank $\le2$, arbitrary $p_2,p_3$ are allowed at $m=4$: Theorem~\ref{thm:H12}.)
\end{remark}

\begin{proposition}\label{prop:H1}
For all quadrics $p_2,\dots,p_{m-1},q$,
\begin{multline*}
\Done_e(p_2,\dots,p_{m-1},q)\\
=\Big[T_0(q)+T_1(q)+\per\Gram(p,q)-\per\Gram(\ell_e^2,p,q)\Big]+T_2(q).
\end{multline*}
Consequently $\mathrm{H1}(m)\Rightarrow\Done(m)$; in particular $\mathrm{H1}(4)\Rightarrow\Done(4)$. The weight $1$ on $T_1(q)$ is optimal, already for products.
\end{proposition}
\begin{proof}
Apply \eqref{eq:D1alt} with $P=p_2\cdots p_{m-1}q$, and note $\nm{\ell_eP}^2=\nm{qF}^2=T_0+T_1+T_2$. Since $T_2\ge0$, the implications follow.
For the weight, take $e=e_1$, $p_2=z_2z_3$, $p_3=z_4z_5$ and $q=z_1^2$. Then $T_0=2$, $T_1=4$, $T_2=0$, and $\per\Gram(\ell_e^2,p,q)-\per\Gram(p,q)=8-2=6$. So $T_0+\theta T_1\ge6$ forces $\theta\ge1$; at $\theta=1$ we have equality.
\end{proof}
For fixed $e$ and fixed products $p_2,p_3$, the left side of $\mathrm{H1}(4)$ is a Hermitian form in $q$ that depends on $F$ only through $\nm F^2$ and the Gram matrix of the derivatives $\pd_kF$. The right side depends on $q$ only through $\nm q^2$, $\ip q{\ell_e^2}$, $\ip q{p_2}$ and $\ip q{p_3}$. Thus $\mathrm{H1}(4)$ is an operator inequality on $\mathrm{Sym}^2(\C^d)$: for each $(e,p_2,p_3)$, a Hermitian form in the free test quadric $q$ must be positive semidefinite. Theorem~\ref{thm:H12} proves this inequality for every test quadric $q$ of rank $\le2$, even for arbitrary $p_2,p_3$; in particular $\mathrm{H1}(4)$ holds when $p_2,p_3,q$ are all products, and this is enough for $\Done(4)$. When $p_2,p_3$ are products and $q$ has rank $\ge3$, we do not know whether $\mathrm{H1}(4)$ holds; Remarks~\ref{rem:H1gen} and~\ref{rem:rank3} show that there the product condition is essential; we have no example with $q$ of rank $4$.

\subsection{Numerical evidence}
The following is numerical evidence, not proof; local optimisation cannot exclude a small negative region far from all starts.

\begin{evidence}[$\Done(m)$, $m=5,6$]\label{ev:D1}
The scale-invariant ratio $\Done_e/\nm{\ell_eP}^2$ was minimised by multistart L-BFGS from about $6200$ ($m=5$) and $6000$ ($m=6$) random and structured starts, with complex and real data and $d=2,\dots,8$. No value below $-2.4\cdot10^{-14}$ (roundoff at exact zeros) was found. The minimum is positive for $d\le m-2$ and $0$ for $d\ge m-1$; the zeros found are, up to symmetry, the families of Proposition~\ref{prop:D1props}(d) and the decoupled configurations ($e$ orthogonal to all atoms, blocks giving equality in (I)).
\end{evidence}

\begin{evidence}[$\cut_{1/2}(m,2)$ and $\mathrm{H1}(4)$]
$T_0+\frac12T_1\ge\per G$ for products of linear forms was tested from about $5400$ and $3200$ structured starts at $m=5,6$; the smallest value of the ratio to $\per A$ was $0$. $\mathrm{H1}(4)$ with products $p_2,p_3$ and a test quadric $q$ of rank $\ge3$ (the case not covered by Theorem~\ref{thm:H12}) was tested by about $600$ optimisation runs over $(e,p_2,p_3,q)$ and by minimising the smallest eigenvalue of the Hermitian form in $q$ with about $900$ restarts, $d=2,\dots,8$; no negative value was found.
\end{evidence}

\subsection{Five blocks}\label{ss:five}
We record what the method of \S\ref{sec:four} faces at five blocks. Let $\Phi_5(e;a,b,c;q)=T_0(q)+T_1(q)+\per\Gram(a,b,c,q)-\per\Gram(\ell_e^2,a,b,c,q)$, with $T_r(q)$ the cut terms of $q$ against $\ell_e\,abc$, so that $\Done_e(a,b,c,q)=\Phi_5+T_2(q)$ by Proposition~\ref{prop:H1}. The five-block analogue of Theorem~\ref{thm:H12}, $\Phi_5\ge0$ when $q$ has rank $\le2$, is supported numerically: about $3200$ local minimisations ($d=2,\dots,8$, with $a,b,c$ products or arbitrary quadrics) found no negative value. With a test quadric of rank $\ge3$ it is false: for $e=e_1$, $a=q=z_2^2+\dots+z_6^2$, $b=z_7^2$ and $c=z_8^2$ one has $\Phi_5=-80$, while $\Done_e(a,b,c,q)>0$. Numerically, a certificate of the four-block type (Gram forms in covariants of all conjugation classes, as in Lemma~\ref{lem:sectors}) is already infeasible on the slice $q=\ell_e^2$ for arbitrary $a,b,c$: the semidefinite solver returns a strict infeasibility witness, while the same code finds the four-block certificates feasible.

\section{Four blocks}\label{sec:four}

Throughout this section $a,b,c$ are quadrics on $\C^d$, $e$ is a unit vector, and $T_0,T_1,T_2$ are the cut terms of $c$ against $F=\ell_e\,ab$ (Definition~\ref{def:T}). We write
\[\Phi_e(a,b,c)=T_0+T_1+\per\Gram(a,b,c)-\per\Gram(\ell_e^2,a,b,c).\]
This is the left side minus the right side of $\mathrm{H1}(4)$, with $(p_2,p_3)=(a,b)$ and with $c$ as the test quadric, except that $a,b$ are not required to be products.

\subsection{Statements}

\begin{theorem}[Four-block theorem; computer-assisted]\label{thm:H12}
For every $d$, every unit vector $e\in\C^d$, all quadrics $a,b$ on $\C^d$ and every quadric $c$ of rank at most two,
\[T_0+T_1+\per\Gram(a,b,c)\ \ge\ \per\Gram(\ell_e^2,a,b,c),\qquad\text{i.e. }\ \Phi_e(a,b,c)\ge0 .\]
\end{theorem}

The proof occupies \S\S\ref{ss:frame}--\ref{ss:proof}. Two of its lemmas (the target lemma, Lemma~\ref{lem:target}, and the sector certificate lemma, Lemma~\ref{lem:sectors}) are reduced, by the arguments given there, to finitely many exact checks on explicit integer and rational data, which were done by computer in exact arithmetic (\S\ref{sec:status}).

\begin{corollary}[$\Done(4)$]\label{cor:D14}
Let $e$ be a unit vector and $a,b,c$ quadrics, at least one of which has rank $\le2$. Then $\Done_e(a,b,c)\ge0$. In particular Conjecture~\ref{conj:D1} holds for $m=4$.
\end{corollary}
\begin{proof}
By \eqref{eq:D1alt}, $\Done_e(a,b,c)=\nm{\ell_eabc}^2+\per\Gram(a,b,c)-\per\Gram(\ell_e^2,a,b,c)$ is symmetric in $(a,b,c)$, so we may assume that $c$ has rank $\le2$. Proposition~\ref{prop:H1} with $m=4$, $(p_2,p_3)=(a,b)$ and test quadric $c$ gives
\[\Done_e(a,b,c)=\Phi_e(a,b,c)+T_2,\]
and $T_2\ge0$. Conclude with Theorem~\ref{thm:H12}.
\end{proof}

\begin{corollary}[Four blocks]\label{cor:42}
\begin{enumerate}[label=(\alph*)]
\item Let $q_1,\dots,q_4$ be quadrics such that $q_1$ and at least one of $q_2,q_3,q_4$ have rank $\le2$. Let $T_r$ be the cut terms of $q_1$ against $q_2q_3q_4$ and $G=\Gram(q_1,\dots,q_4)$. Then $T_0+\frac12T_1\ge\per G$, and hence
\[\nm{q_1q_2q_3q_4}^2-\per G\ \ge\ \tfrac12T_1+T_2 .\]
\item $\cut_{1/2}(4,2)$ and (I) at $(4,2)$. For every PSD $8\times8$ matrix $A$ in $2\times2$ blocks and every block $i$,
\[\per A-\per G\ \ge\ \tfrac12T_1^{(i)}+T_2^{(i)}\ \ge\ 0,\]
where $T_r^{(i)}$ are the cut terms of block $i$.
\item (II) at $(4,2)$. If $\per A_{ii}>0$ for $i=1,\dots,4$, then $\per A=\per G$ if and only if $A=A_{11}\oplus\cdots\oplus A_{44}$.
\end{enumerate}
\end{corollary}
Parts (b) and (c) are compared with \cite{Tu} in Remark~\ref{rem:tuavg}.
\begin{proof}
(a) As in the proof of Theorem~\ref{thm:cut}: after adjoining a variable, $d\ge2$; if $q_1=0$ both sides vanish; otherwise a unitary substitution brings $q_1$ to $s(z_1^2+tz_2^2)$ with $s>0$, $t\in[0,1]$, and by homogeneity $s=1$. A unitary substitution does not change ranks. Proposition~\ref{prop:identity} with $m=4$ gives
\[T_0+\tfrac12T_1-\per G=2\Done_{e_1}(q_2,q_3,q_4)+2t^2\Done_{e_2}(q_2,q_3,q_4)+R\big(c^{(1)}-tc^{(2)}\big).\]
The first two terms are $\ge0$ by Corollary~\ref{cor:D14}, and $R\ge0$ by Lemma~\ref{lem:laplace}. Finally $\nm{q_1q_2q_3q_4}^2=T_0+T_1+T_2$.
(b) and (c) are Theorem~\ref{thm:red}(b),(c) for $m=4$, whose hypothesis $\Done(4)$ holds by Corollary~\ref{cor:D14}. (Part (b) is also the special case of (a) in which all $q_j$ are products.)
\end{proof}

\begin{remark}
Corollary~\ref{cor:42}(a) contains the inequality $\nm{q_1q_2q_3q_4}^2\ge\per\Gram(q_1,\dots,q_4)$ whenever two of the four quadrics have rank $\le2$ and the other two are arbitrary. We do not know whether the rank conditions can be removed altogether. The cut inequality itself needs the rank condition on the cut form (Proposition~\ref{prop:sharp}(b)).
\end{remark}

\begin{remark}[The rank hypothesis on $c$]\label{rem:rank3}
Theorem~\ref{thm:H12} fails for some $c$ of rank $3$ when $a$ is not a product. Let $e=e_1$ and
\[a=6z_1^2+8z_1z_2+9z_2^2-6z_3^2,\qquad b=z_4^2,\qquad c=3z_1^2-4z_1z_2+4z_2^2-3z_3^2 ,\]
so that $a$ and $c$ have rank $3$. Then $\Phi_e(a,b,c)=-1216$, while $T_2=47360$ and $\Done_e(a,b,c)=46144>0$. Remark~\ref{rem:H1gen} gives failures with the test quadric equal to $p_2$, of rank $r\ge5$. In both examples $\Phi_e<0<\Done_e$: the deficit comes entirely from discarding $T_2$.
\end{remark}

\subsection{Frame and homogenisation}\label{ss:frame}

\begin{lemma}[Frame lemma]\label{lem:frame}
It suffices to prove Theorem~\ref{thm:H12} for $d=3+\mu$ ($\mu\ge0$), coordinates $z=(z_1,z_2,z_3,z')$ with $z'\in\C^\mu$, $c$ a quadric in $z_1,z_2$ only, and $e=\kappa e_1+\sigma e_3$ with $\kappa,\sigma\ge0$, $\kappa^2+\sigma^2=1$.
\end{lemma}
\begin{proof}
If $c=0$ then $\Phi=0$ (the last row of each Gram matrix vanishes). Adjoining variables changes nothing, so let $d\ge3$. All terms of $\Phi$ are unchanged if the same unitary substitution $z\mapsto Uz$ is applied to $\ell_e,a,b,c$ (Lemma~\ref{lem:adj}(c) and Definition~\ref{def:T}); it maps $\ell_e$ to $\ell_{e'}$ with $e'$ a unit vector and preserves ranks. By Takagi (\S\ref{sec:prelim}), $c=\sum_{i,j\le2}C_{ij}\ell_{w_i}\ell_{w_j}$ for orthonormal $w_1,w_2$; let $W=\operatorname{span}(w_1,w_2)$ and $P_W$ the orthogonal projection. Choose an orthonormal basis $f_1,f_2,f_3,\dots$ with $f_1,f_2\in W$, $P_We=\kappa f_1$ and $e-P_We=\sigma f_3$, where $\kappa=\nm{P_We}$ and $\sigma=\nm{e-P_We}$ (if $P_We=0$ or $e\in W$, choose $f_1$ resp.\ $f_3$ arbitrarily). The substitution with $\ell_{f_k}\mapsto z_k$ is unitary, maps $c$ to a quadric in $z_1,z_2$ and $\ell_e$ to $\kappa z_1+\sigma z_3$.
\end{proof}

From now on we use the coordinates of Lemma~\ref{lem:frame}, but allow any real $(\kappa,\sigma)$ and put $e=\kappa e_1+\sigma e_3$ (not necessarily a unit vector) and $\rho=\kappa^2+\sigma^2$. Define the \emph{homogenised gap}
\[\Phi^{\rm hom}(\kappa,\sigma)=\rho\,(T_0+T_1)+\rho^2\per\Gram(a,b,c)-\per\Gram(\ell_e^2,a,b,c),\]
with $T_r$ the cut terms of $c$ against $\ell_e\,ab$.
Each term is a polynomial in $(\kappa,\sigma)$: $T_0$ and $T_1$ are Hermitian forms in $e$, hence quadratic polynomials in the real parameters $\kappa,\sigma$, and $\per\Gram(\ell_e^2,a,b,c)$ is a polynomial of degree $4$ in them. Replacing $e$ by $\lambda e$ ($\lambda>0$) multiplies $T_0$ and $T_1$ by $\lambda^2$ and $\per\Gram(\ell_e^2,a,b,c)$ by $\lambda^4$ (every term of that permanent contains $G_{11}$ or $G_{1j}G_{i1}$). Hence $\Phi^{\rm hom}$ is a real form of degree $4$ in $(\kappa,\sigma)$, and
\[\Phi^{\rm hom}(\kappa,\sigma)=\rho^2\,\Phi_{e/\sqrt\rho}(a,b,c)\qquad((\kappa,\sigma)\ne0).\]
It is a polynomial in the coefficients of $a,\ov a,b,\ov b$ of multidegree $(1,1,1,1)$ (each term of each permanent uses every row once linearly and every column once antilinearly), and a Hermitian form in $c$. By Lemma~\ref{lem:frame}, Theorem~\ref{thm:H12} is equivalent to
\begin{equation}\label{eq:quadrant}
\Phi^{\rm hom}(\kappa,\sigma)\ge0\qquad\text{for all }\kappa,\sigma\ge0,\ \text{all }\mu,\ a,b,\ \text{and } c\in\C[z_1,z_2]_2 .
\end{equation}

\begin{remark}[Why the frame uses real $\kappa,\sigma$]\label{rem:complexe}
For complex $\kappa,\sigma$ (with $\rho=|\kappa|^2+|\sigma|^2$) the homogenised gap is a Hermitian form of degree $(2,2)$ in $(\kappa,\sigma)$, but in general not a sum $\sum_k|h_k(\kappa,\sigma)|^2$ with holomorphic polynomials $h_k$: for $a=z_4^2$, $b=z_1z_3$, $c=z_2^2$ one has $\Phi^{\rm hom}=4\big(|\kappa|^2-|\sigma|^2\big)^2$, which vanishes on $|\kappa|=|\sigma|$, while a holomorphic $h_k$ vanishing there is zero (for fixed $\sigma\ne0$ it vanishes on a circle). In the real frame this example gives $4(\kappa^2-\sigma^2)^2$.
\end{remark}

\subsection{Pieces, labels and the exact target}\label{ss:target}
Write a quadric $h=z^{\mathsf T}Hz$ through its \emph{pieces}: the six scalars $H_{11},2H_{12},H_{22},2H_{13},2H_{23},H_{33}$; the three vectors $2H_{1,z'},2H_{2,z'},2H_{3,z'}\in\C^\mu$; and the symmetric matrix $H_{z'z'}$. For $c\in\C[z_1,z_2]_2$ write $g(c)=(g_1,g_2,g_3)=(C_{11},2C_{12},C_{22})$.
A \emph{label} is a complete contraction of pieces: choose a piece of $a$, of $\ov a$, of $b$ and of $\ov b$, and contract all indices in $\{1,\dots,\mu\}$ of the pieces of $a$ and $b$ against those of $\ov a$ and $\ov b$, according to a bipartite multigraph between $\{a,b\}$ and $\{\ov a,\ov b\}$. For $h=a$ write $M_a=H_{z'z'}$ for the matrix piece, $v^a_k=2H_{k,z'}$ ($k=1,2,3$) for the vector pieces, and $s^a_{kk}=H_{kk}$, $s^a_{kl}=2H_{kl}$ ($k<l\le3$) for the scalar pieces; similarly for $b$. For example
\[\ov{s^a_{11}}\;s^b_{11}\sum_{s,t}(M_a)_{st}\ov{(M_b)_{st}}\qquad\text{and}\qquad \ov{s^b_{11}}\sum_{s,t}(v^a_1)_s\,(v^b_2)_t\,\ov{(M_a)_{st}}\]
are labels: the first uses the pieces $M_a$, $\ov{s^a_{11}}$, $s^b_{11}$, $\ov{M_b}$ and two edges between $a$ and $\ov b$; the second uses $v^a_1$, $\ov{M_a}$, $v^b_2$, $\ov{s^b_{11}}$, one edge between $a$ and $\ov a$ and one between $b$ and $\ov a$. Both occur in the target of Lemma~\ref{lem:target} (for instance with $\ov{g_1}g_1\kappa^2\sigma^2$ and coefficient $176$, resp.\ with $\ov{g_2}g_1\kappa^2\sigma^2$ and coefficient $32$). A label has at most four edges, is a polynomial of multidegree $(1,1,1,1)$ in $(a,\ov a,b,\ov b)$, and is invariant under the group $U(\mu)$ of unitaries acting on $z'$ alone. A \emph{label monomial} is a product $L(a,b)\,\ov{g_p(c)}\,g_q(c)\,\kappa^r\sigma^{4-r}$ of a label $L$, one conjugated and one unconjugated $c$-piece ($p,q\in\{1,2,3\}$) and a monomial of degree $4$ in $\kappa,\sigma$; it is specified by the tuple $(L,p,q,r)$.

\emph{Tensors and pairings.} For an $n$-tensor $T\in(\C^d)^{\otimes n}$, not necessarily symmetric, let
\[p_T(z)=\sum_{I\in[d]^n}T_I\,z_{i_1}\cdots z_{i_n},\qquad I=(i_1,\dots,i_n),\]
and for $\pi\in S_n$ write $I\pi=(i_{\pi(1)},\dots,i_{\pi(n)})$. For a $k$-tensor $T$ and an $l$-tensor $S$, $p_{T\otimes S}=p_Tp_S$. Thus a quadric $h=z^{\mathsf T}Hz$ is $p_H$, $\ell_e=p_e$, $\ell_e^2=p_{e\otimes e}$, and $F=\ell_e\,ab=p_{e\otimes A\otimes B}$ when $a=p_A$, $b=p_B$ with $A,B$ symmetric.

\begin{lemma}[Fischer-pairing lemma]\label{lem:pairing}
Let $T,S\in(\C^d)^{\otimes n}$ be arbitrary $n$-tensors.
\begin{enumerate}[label=(\alph*)]
\item $\displaystyle\ip{p_T}{p_S}=\sum_{\pi\in S_n}\ \sum_{I\in[d]^n}T_I\,\ov{S_{I\pi}}$.
\item For $k\in[d]$, $\pd_kp_T=\sum_{s=1}^np_{T^{(s\leftarrow k)}}$, where $T^{(s\leftarrow k)}\in(\C^d)^{\otimes(n-1)}$ is obtained from $T$ by fixing its $s$-th index to $k$.
\end{enumerate}
\end{lemma}
\begin{proof}
(a) On $(\C^d)^{\otimes n}$ use the inner product $\langle X,Y\rangle=\sum_IX_I\ov{Y_I}$, and let $(\pi X)_I=X_{I\pi}$ and $\mathrm{Sym}=\frac1{n!}\sum_{\pi\in S_n}\pi$. Each $\pi$ permutes the index set, so it is unitary, and $\pi^{-1}$ is also in $S_n$; hence $\mathrm{Sym}$ is self-adjoint, and it is idempotent. Put $P=\mathrm{Sym}\,T$ and $Q=\mathrm{Sym}\,S$. Then $p_T=p_P$, and since $P_I$ depends only on the multi-index $\alpha$ of $I$ (the exponent of $z_{i_1}\cdots z_{i_n}$) and exactly $n!/\alpha!$ index tuples have multi-index $\alpha$, the coefficient of $z^\alpha$ in $p_T$ is $\frac{n!}{\alpha!}P_\alpha$, where $P_\alpha$ is that common value. Therefore
\[\ip{p_T}{p_S}=\sum_\alpha\alpha!\Big(\frac{n!}{\alpha!}\Big)^2P_\alpha\ov{Q_\alpha}=n!\sum_\alpha\frac{n!}{\alpha!}P_\alpha\ov{Q_\alpha}=n!\sum_IP_I\ov{Q_I}=n!\,\langle\mathrm{Sym}\,T,\mathrm{Sym}\,S\rangle .\]
Finally $n!\langle\mathrm{Sym}\,T,\mathrm{Sym}\,S\rangle=n!\langle T,\mathrm{Sym}\,S\rangle=\sum_\pi\langle T,\pi S\rangle$, which is the right side of (a).
(b) Differentiate each monomial $z_{i_1}\cdots z_{i_n}$ by the product rule: the $s$-th factor contributes when $i_s=k$, leaving the monomial of the other $n-1$ indices.
\end{proof}

\begin{lemma}[Target lemma; computer-assisted]\label{lem:target}
There are integers $t_{L,p,q,r}$, one for each label monomial, given explicitly in the certificate package (\S\ref{sec:status}), such that for every $\mu\ge0$, all quadrics $a,b$ on $\C^{3+\mu}$, all $c\in\C[z_1,z_2]_2$ and all real $\kappa,\sigma$:
\[\Phi^{\rm hom}(\kappa,\sigma)=\sum_{L,p,q,r}t_{L,p,q,r}\;L(a,b)\;\ov{g_p(c)}\,g_q(c)\;\kappa^r\sigma^{4-r}.\]
Here $L$ runs over labels, $p,q\in\{1,2,3\}$ and $r\in\{0,\dots,4\}$.
\end{lemma}
\begin{proof}
Write $a=p_A$, $b=p_B$, $c=p_C$ with $A,B,C$ symmetric, and $e=\kappa e_1+\sigma e_3$ (real entries, so $\ov e=e$). We expand each of the four terms of $\Phi^{\rm hom}$ into \emph{networks}: products of one entry of each of $A,\ov A,B,\ov B,C,\ov C$ and of several entries of $e$, in which every index slot carries an index, every index occurs in exactly two slots, and all indices are summed over $[d]$.
\begin{itemize}
\item $T_0=\nm c^2\nm F^2$ with $F=p_{e\otimes A\otimes B}$: by Lemma~\ref{lem:pairing}(a), $2\cdot5!=240$ networks.
\item $T_1=\sum_j\nm{(\pd_jc)^*(\pd)F}^2$: since $(\pd_jc)^*(\pd)=2\sum_k\ov{C_{jk}}\pd_k$, Lemma~\ref{lem:pairing}(b) writes $(\pd_jc)^*(\pd)F$ as $p_{G_j}$ with the $4$-tensor $G_j=2\sum_k\sum_{s=1}^5\ov{C_{jk}}\,(e\otimes A\otimes B)^{(s\leftarrow k)}$; then Lemma~\ref{lem:pairing}(a) gives $5\cdot5\cdot4!=600$ networks, each with coefficient $4$, in which the index $j$ joins $\ov C$ and $C$.
\item $\per\Gram(a,b,c)=\sum_\sigma\prod_i\ip{p_i}{p_{\sigma(i)}}$: with Lemma~\ref{lem:pairing}(a) for $n=2$, $3!\cdot2^3=48$ networks.
\item $\per\Gram(\ell_e^2,a,b,c)$, with $\ell_e^2=p_{e\otimes e}$: $4!\cdot2^4=384$ networks.
\end{itemize}
In each network split the range of every index as $[d]=\{1\}\cup\{2\}\cup\{3\}\cup\{3+1,\dots,3+\mu\}$ and expand. The entries of $e$ vanish outside $\{1,3\}$ ($e_1=\kappa$, $e_3=\sigma$) and those of $C$ outside $\{1,2\}$ ($C_{11}=g_1$, $C_{12}=C_{21}=g_2/2$, $C_{22}=g_3$). An entry of $A$ whose indices both lie in $\{1,2,3\}$ is a scalar piece or half of one ($A_{kk}=s^a_{kk}$, $A_{kl}=s^a_{kl}/2$), $A_{k,3+t}=(v^a_k)_t/2$, and $A_{3+t,3+u}=(M_a)_{tu}$; likewise for $B$. An index that runs over $z'$ (i.e.\ over $\{3+1,\dots,3+\mu\}$) joins a slot of $A$ or $B$ to a slot of $\ov A$ or $\ov B$: in Lemma~\ref{lem:pairing}(a) every index joins a slot of $p_T$ to a slot of $\ov S$, and the only other indices (the indices $j,k$ in $T_1$) meet $C$ or $\ov C$, which, like $e$, have no $z'$-entries. Hence each resulting term is a rational multiple of $\kappa^r\sigma^{s}\,\ov{g_p}\,g_q\,L(a,b)$, where $L$ is the label whose pieces are those met at the four nodes $A,\ov A,B,\ov B$ and whose edges are the $z'$-indices; since $M_a$, $M_b$ are symmetric, $L$ depends only on the pieces and the edge multiplicities. Multiplying the four terms by $\rho$, $\rho$, $\rho^2$ and $-1$ (so that $r+s=4$) and collecting, we obtain $\Phi^{\rm hom}=\sum\tau_{L,p,q,r}L\,\ov{g_p}g_q\kappa^r\sigma^{4-r}$ with explicit rational $\tau$. No step depends on $\mu$: the $z'$-sums stay symbolic (for $\mu=0$ they are empty, and every label with an edge vanishes), so this identity holds for all $\mu\ge0$ at once.

The computer part is the comparison $\tau=t$. The program \texttt{independent/ref\_target.py} of the certificate package (\S\ref{sec:status}) enumerates the $240+600+48+384$ networks, carries out the splitting of every index in exact rational arithmetic, and compares the resulting coefficients $\tau_{L,p,q,r}$ with the stored integers $t_{L,p,q,r}$: they agree for every label monomial ($11{,}927$ of them nonzero, all integers). This proves the lemma.
\end{proof}

\subsection{The sector certificates}\label{ss:sectors}
\emph{Covariants.} A covariant $x$ is specified by the following data (this is the encoding of \S\S3--4 of the README of the certificate package, where pieces are called components):
\begin{itemize}
\item a piece $\tilde a$ of $a$ or of $\ov a$ and a piece $\tilde b$ of $b$ or of $\ov b$ (\S\ref{ss:target}); each of their index slots (none for a scalar piece, one for a vector piece, two for the matrix piece) carries an index letter;
\item a factor $\tilde g$, which is one of $g_1,g_2,g_3$ or its complex conjugate, and a monomial $\kappa^n\sigma^{n'}$;
\item an ordered list $O=(o_1,\dots,o_k)$ of distinct letters, the \emph{free} indices; every free letter occurs in exactly one slot of $\tilde a,\tilde b$, and every other letter (a \emph{summed} index) occurs once in $\tilde a$ and once in $\tilde b$.
\end{itemize}
It denotes the tensor $x\in(\C^\mu)^{\otimes k}$, $k\le4$, with entries
\[x[t_1,\dots,t_k]=\kappa^n\sigma^{n'}\,\tilde g\sum_{\text{summed indices}}\tilde a[\cdot]\,\tilde b[\cdot]\qquad(o_s\text{ set to }t_s,\ s=1,\dots,k),\]
all indices running over $\{1,\dots,\mu\}$. Its \emph{class} says which factors are conjugated:
\[\varnothing:\ a\otimes b\otimes c,\qquad (c):\ a\otimes b\otimes\ov c,\qquad (a):\ \ov a\otimes b\otimes c,\qquad (b):\ a\otimes\ov b\otimes c .\]
Summed indices are allowed only in classes $(a)$ and $(b)$ (all stored covariants satisfy this), so that each joins a conjugated and an unconjugated piece. Two covariants $x,y$ have the \emph{same shape} if they have the same class, the same number $k$ of free indices, and, for each position $s\le k$, the same \emph{variance} at $s$: the piece carrying $o_s$ is conjugated in both or in neither. (Whether that piece comes from $a$ or from $b$ may differ between $x$ and $y$.) For covariants of the same shape put
\[\ip xy=\sum_{t\in\{1,\dots,\mu\}^k}\ov{x[t]}\,y[t];\]
thus free indices are identified by position, not by letter. Expanding this finite sum term by term, every index joins exactly two pieces, one unconjugated and one conjugated: a summed index of $x$ joins the two pieces of $x$, whose conjugation flags differ and still differ after conjugating $x$ (likewise for $y$); and the free position $s$ joins the piece of $\ov x$ carrying it, whose variance is flipped by the conjugation, with the piece of $y$ carrying it, whose variance is that of $x$. Moreover the four pieces are one each of $a,\ov a,b,\ov b$, and the two $c$-factors are one $g$ and one $\ov g$. So the expansion is literally one label (the checkers reject any pair of covariants for which some index would join two unconjugated or two conjugated pieces), and we obtain the \emph{contraction identity}
\begin{equation}\label{eq:contr}
\ip xy=L_{x,y}(a,b)\;\ov{g_p(c)}\,g_q(c)\;\kappa^{n_x+n_y}\sigma^{n'_x+n'_y},
\end{equation}
valid for every $\mu$ at once. Here $L_{x,y}$ is the label whose edges are the indices just described, $\kappa^{n_x}\sigma^{n'_x}$ and $\kappa^{n_y}\sigma^{n'_y}$ are the monomials of $x$ and $y$, and $g_p,g_q$ come from the $c$-factors: in classes $\varnothing,(a),(b)$, $x$ carries $g_p$ and $y$ carries $g_q$; in class $(c)$, $x$ carries $\ov{g_q}$ and $y$ carries $\ov{g_p}$. When $n_x+n_y+n'_x+n'_y=4$, the right side is the label monomial $(L_{x,y},p,q,n_x+n_y)$. (For the covariants of $S_0$ below $n+n'=2$, so the degree is $4$; for those of $S_1$, $n=n'=0$.) Lemma~\ref{lem:sectors} below is a statement about the stored data, and its precise meaning is fixed by this encoding, which we treat as part of the statement. If $Q$ is a real symmetric positive semidefinite matrix and $x_1,\dots,x_\ell$ are covariants of one shape, then
\[\sum_{i,j}Q_{ij}\ip{x_i}{x_j}=\sum_k\lambda_k\Big\|\sum_ju_{kj}x_j\Big\|^2\ \ge0,\qquad Q=\sum_k\lambda_ku_ku_k^{\mathsf T}\]
for real $\kappa,\sigma$. Forms of classes $(a)$, $(b)$, $(c)$ are ``partial transposes'' when $\Phi^{\rm hom}$ is viewed as a Hermitian operator on $a\otimes b\otimes c$; they are still squared norms of vectors.

\emph{Sectors.} The rays through $(1,0),(3,1),(1,1),(3,4),(1,3),(0,1)$ cut the closed quadrant $\{\kappa,\sigma\ge0\}$ into five closed sectors. For the sector $S$ between the rays through $\delta_1=(\kappa_1,\sigma_1)$ and $\delta_2=(\kappa_2,\sigma_2)$ (in counterclockwise order; nonnegative integers; called d1, d2 in the package) put
\[m_S(\kappa,\sigma)=(\kappa_1^2\sigma^2-\sigma_1^2\kappa^2)(\sigma_2^2\kappa^2-\kappa_2^2\sigma^2)=(\kappa_1\sigma-\sigma_1\kappa)(\kappa_1\sigma+\sigma_1\kappa)(\sigma_2\kappa-\kappa_2\sigma)(\sigma_2\kappa+\kappa_2\sigma).\]
If $(\kappa,\sigma)=\alpha\delta_1+\beta\delta_2$ with $\alpha,\beta\ge0$, then $\kappa_1\sigma-\sigma_1\kappa=\beta\det(\delta_1,\delta_2)\ge0$ and $\sigma_2\kappa-\kappa_2\sigma=\alpha\det(\delta_1,\delta_2)\ge0$, where $\det(\delta_1,\delta_2)=\kappa_1\sigma_2-\sigma_1\kappa_2>0$, and the other two factors are $\ge0$ on the quadrant. So $m_S\ge0$ on $S$, and $m_S=0$ on its two boundary rays.

\begin{lemma}[Sector certificate lemma; computer-assisted]\label{lem:sectors}
For each of the five sectors $S$ there are real symmetric positive semidefinite matrices, given explicitly in the accompanying certificate package (\S\ref{sec:status}; covariants encoded as described above and in \S\S3--4 of its README), such that
\begin{equation}\label{eq:cert}
\Phi^{\rm hom}(\kappa,\sigma)=S_0(\kappa,\sigma)+m_S(\kappa,\sigma)\,S_1
\end{equation}
for all real $\kappa,\sigma$, every $\mu\ge0$, all quadrics $a,b$ on $\C^{3+\mu}$ and all $c\in\C[z_1,z_2]_2$, where
\begin{itemize}
\item $S_0=\sum_{\bk}\sum_{i,j}(Q^0_{\bk})_{ij}\ip{X_{\bk,i}}{X_{\bk,j}}$, where $X_{\bk,i}$ runs over the covariants of block $\bk$, each carrying a monomial $\kappa^n\sigma^{2-n}$ ($n=0,1,2$);
\item $S_1=\sum_{\bk}\sum_{i,j}(Q^1_{\bk})_{ij}\ip{x_{\bk,i}}{x_{\bk,j}}$, where $x_{\bk,i}$ runs over the covariants of block $\bk$, all with $n=n'=0$;
\end{itemize}
here $\bk$ runs over the blocks of $S_0$ resp.\ $S_1$ (below), $Q^0_{\bk}$, $Q^1_{\bk}$ are their matrices in covariant coordinates, and each block $\bk$ of class $(a)$ is counted together with its twin.
\end{lemma}

The matrices are organised in blocks $\bk$ of covariants with the same shape, torus weight and parity under $z_1\mapsto-z_1$, $\kappa\mapsto-\kappa$ (which fixes $m_S$). Blocks of classes $\varnothing$ and $(c)$ are spanned by the $a\leftrightarrow b$ symmetric and antisymmetric combinations $x\pm x^{\rm swap}$. A block of class $(a)$ enters together with its \emph{twin}: the same Gram form with $a$ and $b$ exchanged, which is of class $(b)$. Each block matrix is $Q_{\bk}=W_{\bk}R_{\bk}W_{\bk}^{\mathsf T}$ with $W_{\bk}$ an integer matrix and $R_{\bk}$ a rational positive definite matrix. Sizes: each sector certificate has $488$ stored blocks with total rank $\sum_{\bk}\operatorname{rank}Q_{\bk}$ (twin copies not counted) equal to $3748$, $3911$, $3911$, $3911$, $3570$ for the five sectors in the order above; the largest $R_{\bk}$ is $62\times62$; between $3919$ and $4128$ distinct covariants occur; the Gram matrices in covariant coordinates, twins included, have between $180{,}978$ and $198{,}530$ nonzero entries; and the identity \eqref{eq:cert} involves at most $16{,}077$ label monomials ($15{,}909$, $16{,}077$, $16{,}077$, $16{,}077$, $15{,}895$; these counts include label monomials that occur in individual terms but whose total coefficient in $S_0+m_SS_1$ is zero; $11{,}927$ remain).

What was checked, in exact rational arithmetic, for each sector:
\begin{enumerate}[label=(\Alph*)]
\item every $R_{\bk}$ is positive definite (by $LDL^{\mathsf T}$ and, independently, by leading principal minors), and every $W_{\bk}$ is an integer matrix;
\item the coefficients of $m_S$ are as stated, its four linear factors are $\ge0$ on both boundary rays, $\det(\delta_1,\delta_2)>0$, and the five sectors chain from $(1,0)$ to $(0,1)$;
\item after expanding every $\ip xy$ by the contraction identity \eqref{eq:contr} and multiplying out $m_S$, the coefficient of every label monomial in $S_0+m_SS_1$ equals that of Lemma~\ref{lem:target};
\item (cross-check, not needed logically) at random exact points with $d$ between $3$ and $7$, inside and outside the sector, $S_0+m_SS_1$ evaluated from the covariant definitions equals $\Phi^{\rm hom}$ computed independently from its definition.
\end{enumerate}
By (C) and the contraction identity \eqref{eq:contr}, \eqref{eq:cert} holds with $\sum t\,L\,\ov{g_p}g_q\kappa^r\sigma^{4-r}$ in place of $\Phi^{\rm hom}$, for every $\mu$; Lemma~\ref{lem:target} then gives \eqref{eq:cert}.

\subsection{Proof of Theorem~\ref{thm:H12}}\label{ss:proof}
By Lemma~\ref{lem:frame} it suffices to prove \eqref{eq:quadrant}. Let $\kappa,\sigma\ge0$; then $(\kappa,\sigma)$ lies in one of the five sectors $S$. In \eqref{eq:cert}, $S_0\ge0$ and $S_1\ge0$ because each is a sum of Gram forms with positive semidefinite real matrices (for real $\kappa,\sigma$ the monomials $\kappa^n\sigma^{2-n}$ are real), and $m_S(\kappa,\sigma)\ge0$. Hence $\Phi^{\rm hom}(\kappa,\sigma)\ge0$. \qed

\begin{remark}[How the certificates were found]\label{rem:search}
The certificates were found numerically, by semidefinite programming after facial reduction, followed by rounding and a correction step after which (C) holds exactly. Since $\Phi$ has zeros at every angle (e.g.\ $\Phi_e(z_4^2,z_5^2,z_2^2)=8+8-16=0$ for every unit $e=\kappa e_1+\sigma e_3$), kernel vectors were imposed. Sectors are used because the problem for a single certificate on the whole quadrant was numerically infeasible with quadratic multipliers and too ill-conditioned for exact rounding with cubic ones; in a sector, $S_0$ alone must certify $\Phi^{\rm hom}$ only on the two boundary rays, where $m_S=0$, and $m_SS_1$ adds slack inside. The proof does not depend on how the certificates were obtained.
\end{remark}

\subsection{Verification}\label{sec:status}
All results outside this section, other than the comparison in Remark~\ref{rem:tuavg}, are proved by hand (the explicit counterexamples are exact evaluations in \texttt{verify.py}, and the numerical evidence of \S\ref{sec:red} is not used anywhere), and so are, in this section, Lemma~\ref{lem:frame} and the homogenisation, Lemma~\ref{lem:pairing}, the expansion of $\Phi^{\rm hom}$ into networks and label monomials in the proof of Lemma~\ref{lem:target}, the contraction identity \eqref{eq:contr}, the sign of $m_S$, and the deductions of Theorem~\ref{thm:H12} and Corollaries~\ref{cor:D14} and~\ref{cor:42}. The remaining steps are exact computations over $\mathbb Q$ or $\mathbb Q(i)$: the enumeration of the $240+600+48+384$ networks, the splitting of their indices and the comparison $\tau=t$ in the proof of Lemma~\ref{lem:target}, and checks (A)--(C) for each sector. Floating point was used only to find the certificates (Remark~\ref{rem:search}).

The certificate package (\ARCHIVE) contains the target of Lemma~\ref{lem:target} and the five sector certificates as plain JSON data (all coefficients and matrix entries as decimal strings; every basis element an explicit integer combination of explicitly described covariants), a README with the formats and checksums, and the checker \texttt{check.py}. Using only the Python standard library and exact rational arithmetic, \texttt{check.py} verifies (A) the positive definiteness of every $R_{\bk}$, (B) the multipliers and the cover of the quadrant by the five sectors, and (C) the five identities coefficient by coefficient, together with the cross-check (D); it runs in about $30$\,s, and perturbed data are rejected. A second, independently written checker (directory \texttt{independent}) contains \texttt{ref\_target.py}, which carries out the computer part of the proof of Lemma~\ref{lem:target} exactly as described there (about $3$\,s), and \texttt{ref\_cert.py}, which re-checks (A)--(C). The archive also contains \texttt{verify.py}, which performs the exact checks of \S\S\ref{sec:prelim}--\ref{sec:red} and \S\ref{sec:rem}, of the explicit examples of this section, and of Lemma~\ref{lem:pairing} on random tensors.

The proof assumes that the stored data, read with the encoding of \S\S3--4 of the README, is what $S_0$ and $S_1$ denote here, and that the checkers implement that encoding, the network expansion of Lemma~\ref{lem:target}, the contraction identity and exact integer and rational arithmetic correctly.

\section{Further remarks}\label{sec:rem}

\begin{remark}[Marcus implies $k$-fold Chollet]\label{rem:chollet}
Let $B_1,\dots,B_k$ be PSD $m\times m$, with $B_a=\Gram(x^{(a)}_1,\dots,x^{(a)}_m)$ in $\C^n$. Place the $k$ copies of $\C^n$ in mutually orthogonal subspaces of $\C^{kn}$, and let block $i$ have atoms $x^{(1)}_i,\dots,x^{(k)}_i$. Then:
\begin{itemize}
\item $A_{ij}=\operatorname{diag}\big((B_1)_{ij},\dots,(B_k)_{ij}\big)$, so $G=B_1\circ\cdots\circ B_k$;
\item $A$ is permutation-similar to $B_1\oplus\cdots\oplus B_k$, so $\per A=\prod_a\per B_a$.
\end{itemize}
Hence (I) at $(m,k)$ implies $\per(B_1\circ\cdots\circ B_k)\le\prod_a\per B_a$; for $k=2$ this is Chollet's conjecture at order $m$ (see \cite{Zh,Wa}).
The implication is elementary, though it does not appear in \cite{Zh} or \cite{Wa}. Chollet's conjecture is proved for $m\le4$ \cite{GH,Hu,Ro}, and proofs for all orders have been announced \cite{Liu,ZhT} (\S\ref{sec:related}). Since Schur products of PSD matrices are PSD, $2$-fold Chollet implies $k$-fold Chollet by iteration.
For $k=2$ and $m=3,4$ the bounds of Corollaries~\ref{cor:32}(a) and~\ref{cor:42}(b) specialise, for each $i$, to $\per B_1\per B_2-\per(B_1\circ B_2)\ge\frac12(d_1o_2+d_2o_1)+o_1o_2$, where $d_a=(B_a)_{ii}\per B_a(i|i)$, $o_a=\per B_a-d_a\ge0$, and $B_a(i|i)$ is $B_a$ with row and column $i$ deleted.
\end{remark}

The following counterexamples rule out natural routes to $\Done(m)$. The data are Gaussian rationals, and $e=e_1$ throughout.

\begin{remark}[The fixed-block step is not sign-definite]
For quadrics $p_2,\dots,p_m$ define
\[\mathrm{Step}_m:=\Done_e(p_2,\dots,p_m)-\nm{p_m}^2\,\Done_e(p_2,\dots,p_{m-1}).\]
An induction on $m$ that always cuts off a prescribed block in this way would need $\mathrm{Step}_m\ge0$. This fails already at $m=3$. Take $a=\ell_{x_1}\ell_{x_2}$ and $b=\ell_{y_1}\ell_{y_2}$ with
\[x_1=(1+i,\,i,\,-1+i),\quad x_2=(1+i,\,1+i,\,i),\quad y_1=(-i,-1,-1),\quad y_2=(-i,\,i,\,i).\]
Then $\Done_e(a,b)=276$, $\nm b^2=14$ and $\Done_e(a)=20$, so $\mathrm{Step}_3=276-280=-4$; for comparison, $\nm{\ell_e ab}^2=1442$. Cutting $a$ instead gives $276-45\cdot4=+96$. So the inequality $\Done(m)\ge\nm{p_m}^2\Done(m-1)$ is false, and $\mathrm{Step}_m$ is not sign-definite. This does not exclude inductions that choose the block depending on the configuration.
\end{remark}

\begin{remark}[Grading by $e$ with the restricted gap fails at $m=4$]
If $a$ is free of $z_1$, \eqref{eq:SOS} shows that $\Done_e(a,b)$ dominates the Marcus gap $\nm{a_0b_0}^2-\per\Gram(a_0,b_0)$ of the restrictions $f_0=f|_{z_1=0}$; the analogue $\Done_e(a,b,c)\ge\nm{a_0b_0c_0}^2-\per\Gram(a_0,b_0,c_0)$ at $m=4$ is false, even for products $a,b,c$ on $\C^3$ with $a$ free of $z_1$. For example, let
\[a=(z_2-iz_3)^2,\qquad b=(z_1+z_2+iz_3)(z_1+iz_2-z_3),\qquad c=\big(z_1-(1+i)z_2+(1-i)z_3\big)^2 .\]
Then $\Done_e(a,b,c)=5312$, $\nm{a_0b_0c_0}^2-\per\Gram(a_0,b_0,c_0)=8192$ and $\nm{\ell_eabc}^2=14400$, so the difference is $-2880=-\frac15\nm{\ell_eabc}^2$.
\end{remark}

\begin{remark}[Strengthenings that fail]
Three further candidate inequalities are false.
\begin{itemize}
\item $\Done(m)$ cannot be strengthened by adding any positive multiple of $\nm{\pd_eP}^2$ or $\nm{\pd_e^2P}^2$ to its right side. At $m=3$ the equality configuration $(a,b)=(z_1^2,z_2^2)$ has $\nm{\pd_eP}^2=\nm{\pd_e^2P}^2=8$. For $m>3$ add blocks $z_3z_4$, $z_5z_6,\dots$ in fresh variables. By Proposition~\ref{prop:D1props}(d) with $s=0$ (the other forms are free of $z_1$ and have disjoint variables, so they give equality in (I)), $\Done$ stays $0$, while both derivative terms keep the value $8$.
\item Replacing $R(c^{(e)})$ by the unprojected term $\tilde R=\sum_{l,l'}\ip{\pd_ep_l}{\pd_ep_{l'}}\per G'[\hat l,\hat l']$, which is $\ge R(c^{(e)})$ because $\Gram(\pd_ep_l)\succeq c\,c^*$, gives a false inequality. Take $e=e_1$ and blocks $(\tfrac35z_1+w_1z_2)(\tfrac35z_1+w_2z_2)$ and $(\tfrac35z_1-w_1z_2)(\tfrac35z_1-w_2z_2)$ with $w_1=\tfrac1{10}-\tfrac34i$ and $w_2=\tfrac35-\tfrac12i$. Then $\nm{\ell_eP}^2-\per G'-\tilde R=-19479157/(2\cdot10^7)$, while $\Done_e\approx1.21$ there.
\item Proposition~\ref{prop:sharp}(b) shows that the cut inequality itself is a rank phenomenon: it fails once $p_1$ has rank $3$, whereas Lemma~\ref{lem:D1} places no rank condition on $a,b$.
\end{itemize}
\end{remark}

\section{Related work}\label{sec:related}

\emph{Refereed literature.} Marcus's conjecture is \cite[Conjecture~9]{MM}; see the surveys \cite{Zh,Wa}. The case $m=2$ is Lieb's \cite{Li}: for PSD $A=\bigl(\begin{smallmatrix}A_{11}&A_{12}\\A_{21}&A_{22}\end{smallmatrix}\bigr)$, the polynomial $\lambda\mapsto\per\bigl(\begin{smallmatrix}\lambda A_{11}&A_{12}\\A_{21}&A_{22}\end{smallmatrix}\bigr)$ has nonnegative coefficients (see \cite{Wa}); for square blocks its top coefficient is $\per A_{11}\per A_{22}$ and its constant coefficient is $|\per A_{12}|^2$, so $\per A\ge\per G$. At $k=2$ the case $m=2$ also follows from Remark~\ref{rem:m2}. Chollet's conjecture, which (I) contains (Remark~\ref{rem:chollet}), is proved for orders $m\le4$ \cite{GH,Hu,Ro}.

\emph{Preprints.} Several recent preprints bear on the conjecture. None was refereed at the time of writing, and we report their statements without having verified the proofs.
\begin{itemize}
\item Tubbenhauer \cite[Thm.~1A.1]{Tu} announces (I) for $m\le4$ and every $k$, and also for $m=5$ with $k\ge3$ and for $k$ large compared to $m$. The cases $(3,k)$ and $(4,2)$ are \cite[Thm.~3D.2]{Tu} and \cite[Thm.~5D.1]{Tu}. His approach is diagrammatic (a calculus of ``symmetric webs'') and shares no steps with ours. The paper contains an expansion of the same kind as $T_0+T_1+T_2$ \cite[Lemma~3A.2, (3A.3)]{Tu}, but it does not seem to state an equality clause or an explicit lower bound for $\per A-\per G$ when $m\ge3$; Remark~\ref{rem:tuavg} describes what its proof gives at $(4,2)$.
\item Yi, Gill and Bu \cite{YGB} treat the case $(3,2)$. They obtain (I) and (II), with equality exactly when $A$ has a zero diagonal entry or is block diagonal, from an exact rational partial-transpose certificate produced by computer.
\item Panorias \cite{Pa} considers $m=4$, $k\ge2$ and block support on a four-cycle ($A_{13}=A_{24}=0$). In that setting he gives the bound $\per A-\per G\ge(k-\frac12)\mathcal E$, where $\mathcal E\ge0$ is built from the permanents $|\per A_{ij}|^2$ of the cycle edges, as well as the equality clause for positive definite $A_{ii}$.
\item Petkov \cite{Pe} announces (I) at $(6,2)$, with the equality clause when every $\per A_{ii}>0$, and refers to a companion paper for $(5,2)$, which we have not seen. The proof decomposes the gap operator into three positive parts certified by exact rational $LDL^{\mathsf T}$ factorisations; the accompanying Lean development verifies these over an explicitly stated representation-theoretic interface. The method is unrelated to ours, and neither a gap bound in terms of cut terms nor $\Done(5)$ is addressed.
\item Lavi's web page \cite{La} announces (I) at $(3,2)$, with the bound $\per A-\per G\ge\frac{14}9\prod_i\per A_{ii}$ when $\operatorname{rank}A\le2$, and the inequality with its equality clause near positive definite diagonal matrices and for $A=vv^*+D$ with $D\ge0$ diagonal; the page gives no proofs.
\end{itemize}
Three further preprints touch individual statements of this paper. The cut expansion $\per A=T_0+T_1+T_2$ appears in Yu \cite{Yu}, which also contains, implicitly, the special case of Theorem~\ref{thm:cut} in which the blocks on the far side of the cut lie in orthogonal planes, and a different bound, $\per A\ge C\per G$ with a constant $C>1$, for $\operatorname{rank}A\le2$. Newton \cite{Ne} addresses $(5,2)$ in special cases; one of them (a block whose smaller squared Takagi coefficient is at most $11/100$) overlaps the case $t=0$ of Proposition~\ref{prop:identity}, a cut block of the form $\ell^2$. Finally, Liu \cite{Liu} and T.~Zhang \cite{ZhT} have each announced a proof of Chollet's conjecture at all orders. This has no bearing on $(5,2)$, because Chollet's inequality is the special case of (I) at $(m,2)$ in which the two atoms of every block lie in two fixed mutually orthogonal subspaces.

\begin{remark}[The bound obtainable from \cite{Tu} at $(4,2)$]\label{rem:tuavg}
Write $\Delta_i=\frac12T_1^{(i)}+T_2^{(i)}\ge0$. Granting the estimates in the proof of \cite[Thm.~5D.1]{Tu}, a computation which we omit gives the averaged bound
\[\per A-\per G\ \ge\ \frac1{12}\sum_{i=1}^4\Delta_i\]
for PSD $8\times8$ matrices in $2\times2$ blocks. This has two consequences. First, the averaged bound already implies (II) at $(4,2)$ under the assumption $\per A_{ii}>0$: equality forces $T_1^{(i)}=0$ for every $i$, and the factorisation argument in the proof of Theorem~\ref{thm:red}(c) applies. Since the clause follows in this way from \cite{Tu}, we do not claim it as new, although \cite{Tu} does not state it. Second, Corollary~\ref{cor:42}(b) gives $\per A-\per G\ge\max_i\Delta_i\ge\frac14\sum_i\Delta_i$, which is at least three times the displayed bound.
\end{remark}

\section*{Acknowledgements}

We thank Daniel Tubbenhauer for helpful correspondence.

\section*{Data availability}

The certificates, the checkers and the script \texttt{verify.py} are available at \ARCHIVE.

\section*{Use of AI}

Anthropic's Claude was used in developing some of the proofs of this paper and in their verification.

\begingroup\raggedright

\endgroup

\end{document}